\documentclass[11pt]{amsart}
\usepackage{amsmath,amssymb,amsthm,mathtools,enumerate}
\usepackage[margin=1.08in]{geometry}
\usepackage{microtype,needspace}
\usepackage{comment}

\usepackage[colorlinks=true,linkcolor=blue,citecolor=blue,urlcolor=blue,pagebackref=true]{hyperref}
\usepackage[capitalise,nameinlink]{cleveref}
\crefname{Thm}{Theorem}{Theorems}
\crefname{Lem}{Lemma}{Lemmas}
\crefname{Prop}{Proposition}{Propositions}
\crefname{Cor}{Corollary}{Corollaries}
\crefname{Rem}{Remark}{Remarks}
\crefname{thmIntr}{Theorem}{Theorems}
\crefname{equation}{}{}
\creflabelformat{equation}{#2(#1)#3}

\renewcommand{\P}{\mathbb P}
\newcommand{\A}{\mathbb A}
\newcommand{\C}{\mathbb C}

\newcommand{\Z}{\mathbb Z}
\newcommand{\E}{\mathcal E}
\renewcommand{\H}{\operatorname H}
\newcommand{\Gr}{\operatorname{Gr}}
\newcommand{\codim}{\operatorname{codim}}

\newcommand{\LG}{\operatorname{LG}}
\newcommand{\Sym}{\operatorname{Sym}}
\newcommand{\Hom}{\operatorname{Hom}}
\newcommand{\Der}{\operatorname{Der}}

\newcommand{\Spec}{\operatorname{Spec}}

\newcommand{\rank}{\operatorname{rank}}

\newcommand{\coker}{\operatorname{coker}}
\newcommand{\Ext}{\operatorname{Ext}}

\newcommand{\SA}{\mathcal{SA}}
\newcommand{\Gm}{\mathbf G_m}
\newcommand{\cM}{\mathcal M}

\newcommand{\PGL}{\operatorname{PGL}}
\newcommand{\Sp}{\operatorname{Sp}}
\newcommand{\PSp}{\operatorname{PSp}}
\newcommand{\SL}{\operatorname{SL}}

\newtheorem{Thm}{Theorem}[section]
\newtheorem{Prop}[Thm]{Proposition}
\newtheorem{Lem}[Thm]{Lemma}
\newtheorem{Cor}[Thm]{Corollary}

\theoremstyle{definition}
\newtheorem{Def}[Thm]{Definition}
\newtheorem{Rem}[Thm]{Remark}

\newtheorem{thmIntr}{Theorem}

\title[Canonical Curves from Self-Associated Points]{Canonical Curves from Self-Associated Points}
\author[\'Angel David R\'ios Ortiz]{\'Angel David R\'ios Ortiz}
\address{Instituto de Matem\'aticas,
Universidad Nacional Aut\'onoma de M\'exico,\newline
Unidad Cuernavaca,
Av. Universidad s/n,
Col. Lomas de Chamilpa,
62210 Cuernavaca,
Morelos,
M\'exico}
\email{david.rios@im.unam.mx}
\date{}
\begin{document}
\raggedbottom
\begin{abstract}
We use graded deformation theory to reconstruct canonical curves and their ambient geometry from self-associated point configurations. We prove Petrakiev's conjectures in genera $8$ and $9$, obtain birational reconstruction in genus $10$, and show that in genus $11$ a general extendable configuration determines a unique polarized K3 surface whose canonical extensions form a pencil. Finally, we prove that for every $g\geq12$, a general extendable configuration has a unique smooth canonical extension up to projective equivalence. This gives a zero-dimensional counterpart to the extendability of canonical curves on K3 surfaces.
\end{abstract}

\maketitle

\section{Introduction}\label{sec:introduction}

The purpose of this paper is to study a reconstruction problem for canonical curves: 
\begin{center}
\textit{How much of a curve can be recovered from a general hyperplane section? } 
\end{center}
More precisely, let $C\subset\P^{g-1}$ be a smooth non-hyperelliptic canonical curve. A general hyperplane section consists of $2g-2$ points in $\P^{g-2}$ which fail by exactly one to impose independent conditions on quadrics. More generally, a configuration of $2n+2$ points in general linear position in $\P^n$ is called \emph{self-associated} if it has this property or, equivalently, it is projectively equivalent to its Gale transform.

The notion goes back to Castelnuovo's theory of associated point groups \cite{Cas89} and was developed extensively by Coble \cite{Co15,Co16,Co17,Co22}. Low-dimensional cases were studied by Musselman, Bath, and Babbage \cite{Mu18,Ba38,Bab48}, while modern treatments through Gale duality and geometric invariant theory appear in Dolgachev--Ortland \cite{DO88} and Eisenbud--Popescu \cite{EP00}.

In cases where a Mukai model exists, canonical curves and their hyperplane section belong to a longer sequence
\[
X_g\supset S\supset C\supset\Gamma,
\]
where $X_g$ is a homogeneous Mukai variety and $S$ is a polarized K3 surface. Petrakiev \cite{Petrakiev2009} studied the extendability from the zero-dimensional part to the highest dimensional part of the sequence above, proving existence results for linear liftings of self-associated configurations to their corresponding Mukai varieties. This belongs to the classical theory of extendability of projective varieties \cite{Lopez2023}. Related reconstruction problems have also been studied from a computational viewpoint \cite{SchichoSchreyerWeimann2013,GeigerHashimotoSturmfelsVlad2024,BettiKayser2025,Swinarski2025}.

Our first reconstruction problem can be formulated globally as follows. Let $\SA_n$ denote the moduli space of unordered self-associated configurations in $\P^n$. It is irreducible of dimension $n(n+1)/2$, we will recall its construction in \cref{sec:moduli-overview}. Let $\E_g$ be the Hodge bundle over $\cM_g$. A point of $\P(\E_g)$ is a pair $(C,H)$ consisting of a canonical curve and a hyperplane. Taking the hyperplane section defines a rational map
\[
\eta_g:\P(\E_g)\dashrightarrow\SA_{g-2},
\qquad (C,H)\longmapsto[C\cap H].
\]
Its image is the locus of canonically extendable configurations, while its fibers are pairs of canonical extensions together with distinguished hyperplanes that yield the same self-associated configuration. Notice that
\[
\dim\SA_{g-2}-\dim\P(\E_g)=\frac{(g-1)(g-10)}2.
\]
Hence genus $10$ is precisely the case when the dimensions match and one may expect that above it the map should be an immersion. However, dimension alone does not determine the geometry of $\eta_g$. 

Our second reconstruction problem is the \emph{ambient} reconstruction problem, this concerns a finite linear section $\Gamma=X\cap\P(W)$ of a fixed homogeneous variety $X\subset\P(H)$. We ask whether the projective configuration $\Gamma$ determines the linear space $\P(W)$ up to projective automorphisms of $X$. Once such a lifting is known, larger linear spaces containing $W$ may supply further extensions of $\Gamma$. 

Uniqueness of the ambient lifting and uniqueness of the canonical extension are therefore distinct questions: a configuration may determine its ambient lifting while admitting a positive-dimensional family of canonical extensions. This actually happens.

Our main tool in this paper is the graded deformation theory of the affine cone over $\Gamma$. A linear lift give rise to negative graded deformations of this cone, and the negative part of $T^1$ records its infinitesimal extension directions. We show that the natural geometric projection realizes the negative universal deformation. The universality theorem of Pinkham--Looijenga then compares two liftings of the same marked configuration, and the grading recovers their projective geometry from the resulting isomorphism of homogeneous coordinate rings. The same argument gives a criterion for uniqueness of K3 extensions. We now present our main results in each genus.

%Let $C$ be a canonical curve, and let $\widehat C$ be its affine cone. If $T^1_{\widehat{C}}(j)=0$ for $j\leq-2$, then a smooth K3 extension of a canonical curve $C$ is determined, up to projective equivalence fixing $C$, by its projective first-order class. When the Gauss--Wahl map has corank one, this gives uniqueness whenever a smooth K3 extension exists.

\subsection*{Main Results}

In genus $8$ the Mukai model is the Grassmannian $\Gr(2,6)\subset\P^{14}$. Petrakiev proved that the section map
\begin{equation}\label{eq:sectiongenus8}
\Gr(7,\bigwedge^2\C^6)/\SL(6)\dashrightarrow\SA_6
\end{equation}
is dominant and generically finite, and conjectured that it is birational \cite{Petrakiev2009}.

\begin{thmIntr}\label{thm:genus8}
The map \cref{eq:sectiongenus8} is birational. Orthogonal linear section induces a birational equivalence
\[
\SA_6\dashrightarrow\cM_8.
\]
\end{thmIntr}

The uniqueness here concerns the Grassmannian lifting of the fourteen points. Here, the genus $8$ curve in the birational correspondence is the orthogonal section in the dual Grassmannian, rather than a canonical extension containing the original configuration. Conversely, Mukai identifies the corresponding configuration with the naturally embedded Brill--Noether scheme $W^1_5(C)$.

In genus $9$, the Mukai model is the Lagrangian Grassmannian $\LG(3,6)\subset\P^{13}$. Its transverse zero-dimensional linear sections consist of sixteen self-associated points in $\P^7$. Petrakiev conjectured the generic injectivity of
\begin{equation}\label{eq:sectiongenus9}
\Gr(8,\bigwedge^3_0\C^6)/\Sp(6)\dashrightarrow\SA_7,
\end{equation}
where $\bigwedge^3_0\C^6$ is the fourteen-dimensional space of primitive three-forms for a fixed symplectic form on $\C^6$.

\begin{thmIntr}\label{thm:genus9}
The map \cref{eq:sectiongenus9} is birational onto a divisor $D_9\subset\SA_7$. Moreover,
\[
D_9=\overline{\operatorname{Im}(\eta_9)},
\]
and the general fiber of $\eta_9:\P(\E_9)\dashrightarrow D_9$ is birational to $\P^5$.
\end{thmIntr}

Thus a general configuration in $\SA_7$ has no canonical extension, whereas a general configuration in $D_9$ has a unique Lagrangian lifting but a positive-dimensional family of canonical extensions. Indeed, for a fixed eight-dimensional $W\subset H=\bigwedge^3_0\C^6$, the nine-dimensional subspaces containing $W$ are parametrized by $\P(H/W)\simeq\P^5$. The ambient lifting is therefore unique even though the canonical curve is not.

In genus $10$, the two reconstruction problems meet, nicely.

\begin{thmIntr}\label{thm:genus10}
The hyperplane-section map
\[
\eta_{10}:\P(\E_{10})\dashrightarrow\SA_8
\]
is birational. In particular, $\SA_8$ and $\cM_{10}\times\P^9$ are birational.
\end{thmIntr}

A general configuration of eighteen self-associated points therefore determines a unique canonical genus $10$ extension, up to projective equivalence. Since the Hodge bundle is birationally trivial over a dense open subset of $\cM_{10}$, the theorem also identifies the birational type of $\SA_8$ with that of $\cM_{10}\times\P^9$.

The other special case occurs in genus $11$, let
\[
Z_{11}
=
\overline{\operatorname{Im}
\bigl(\eta_{11}:\P(\E_{11})\dashrightarrow\SA_9\bigr)}.
\]

\begin{thmIntr}\label{thm:genus11}
The variety $Z_{11}\subset\SA_9$ has dimension $39$ and codimension $6$. The general fiber of
\[
\eta_{11}:\P(\E_{11})\dashrightarrow Z_{11}
\]
is birational to $\P^1$. A general $\Gamma\in Z_{11}$ determines a unique K3 surface $S\subset\P^{11}$ having $\Gamma$ as a codimension-two linear section. Its smooth canonical extensions are precisely the smooth members of the pencil of hyperplane sections of $S$ through $\Gamma$.
\end{thmIntr}

The naive dimension count gives only $\codim_{\SA_9}Z_{11}\geq5$. The theorem shows that the codimension is six and identifies the geometric source of the additional problem: the configuration retains the K3 surface while the canonical curve varies in a pencil. Thus the reconstruction of a genus $11$ K3 surface descends from a canonical curve to a finite linear section of that curve. Compare with \cite{Mukai1996}.

Our last result concerns curves of genus $12$ and higher. In this range, the dimension count above shows that a general self-associated configuration has no canonical extension. We therefore restrict to the closure of the image,
\[
Z_g=\overline{\operatorname{Im}(\eta_g)}\subset\SA_{g-2}.
\]
and ask whether a general configuration in $Z_g$ determines the curve from which it arises.
\begin{thmIntr}\label{thm:genus12plus}
For every $g\geq12$, the hyperplane-section map $\eta_g$ is birational onto $Z_g$, which has codimension $(g-1)(g-10)/2$ in $\SA_{g-2}$. In particular, a general canonical curve of genus $g$ is determined up to projective equivalence by a general hyperplane section.
\end{thmIntr}

These results parallel the reconstruction of a polarized K3 surface from a smooth hyperplane section, also known as the \emph{Mukai Program} \cite{ArbarelloBrunoSernesi2014, Feyzbakhsh2020}. Let $\mathcal P_g$ parametrize pairs $((S,L),C)$, where $(S,L)$ is a primitively polarized K3 surface of genus $g$ and $C\in|L|$ is smooth. The forgetful map $m_g\colon\mathcal P_g\dashrightarrow\cM_g$ has divisorial image in genus $10$, is birational in genus $11$, and has a one-dimensional general fiber over its image in genus $12$. For every $g\geq13$, it is birational onto its image \cite[Theorem~5]{CilibertoLopezMiranda1993}\cite[\S2.5]{CilibertoDedieuSernesi2020}. The maps $\eta_g$ exhibit the same sequence one genus lower.

\subsection*{Proof strategy and organization of the paper}

The deformation-theoretic arguments follow the same ideas but they use different inputs in each genus. In genus $8$, the vanishing of cotangent-cohomology for the Pl\"ucker algebra identifies the eight quotient directions with the complete negative tangent space. In genus $9$, the six Lagrangian projection directions are shown to be independent, while deformation theory of a general canonical genus $9$ curve gives the upper bound needed. In genus $10$, the corresponding hyperplane-section calculation shows that the negative tangent space is one-dimensional, and any canonical lifting realizes its universal negative deformation. In genus $11$, the negative tangent space is two-dimensional and is realized by projection from the affine cone over the unique K3 surface. The projective lines in this two-dimensional universal base are precisely the canonical extensions, explaining the pencil in \cref{thm:genus11}.

 The moduli spaces of self-associated configurations and the maps $\eta_g$ are recalled first in \cref{sec:moduli-overview}. The deformation-theoretic preliminaries and the graded uniqueness principle are developed in \cref{sec:uniqueness}. Genera are then treated successively in \cref{sec:eight,sec:nine,sec:ten,sec:eleven}.

\subsection*{Conventions}

We work over $\C$ and use $\P(V)$ for the space of one-dimensional subspaces of $V$. Thus $\P(\H^0(K_C))$ parametrizes hyperplanes in $\P(\H^0(K_C)^\vee)$. Configurations are reduced and in linear general position unless otherwise stated.

Throughout the paper, $\cM_g$ denotes the coarse moduli space of smooth curves of genus $g$. When the Hodge bundle $\E_g$ is needed, we work over the open locus $\cM_g^\circ\subset\cM_g$ parametrizing curves with trivial automorphism group and $\E_g:=\pi_*\omega_\pi$ is the rank $g$ bundle associated with the universal curve $\pi:\mathcal C_g^\circ\to\cM_g^\circ$.

\subsection*{Acknowledgements}

I am grateful to Bernd Sturmfels for first drawing my attention to Petrakiev's work. I thank Daniele Agostini and Sachi Hashimoto for conversations about self-associated points, and the participants of the mini-course "Mukai Grassmannians" held at the MPI-MiS in the fall of 2022 for many useful discussions. I also thank Jan Stevens for helpful correspondence concerning his work on deformations. I am indebted to Thomas (Tommaso) Dedieu for his comments and for helpful discussions. Finally, I am especially grateful to Edoardo Sernesi, whose ideas and interest shaped this project and whose comments and suggestions substantially improved the manuscript.

\subsection*{AI disclosure}
ChatGPT (OpenAI) was used during the preparation of this manuscript for language editing, organization, bibliographic assistance, and discussion of mathematical arguments. All mathematical statements, proofs, references, and the final form of the manuscript were checked by the author, who takes full responsibility for their correctness.

\section{Moduli of self-associated configurations}
\label{sec:moduli-overview}

We give here a precise construction of the moduli spaces $\SA_n$ used throughout the paper and recall the basic facts needed later.

Let $n\geq1$ be an integer, $V$ be a complex vector space of dimension $n+1$, and let $m:=2n+2$. Denote by $U_n\subset\P(V)^m$ the open locus of ordered configurations $\mathbf p=(p_1,\ldots,p_m)$ in linear general position, and write $\Gamma_{\mathbf p}\subset\P(V)$ for the corresponding reduced subscheme.

For $\mathbf p\in U_n$, consider the restriction map
\[
\operatorname{ev}_{2,\mathbf p}:
\H^0\bigl(\P(V),\mathcal O_{\P(V)}(2)\bigr)
\longrightarrow
\H^0\bigl(\Gamma_{\mathbf p},\mathcal O_{\Gamma_{\mathbf p}}(2)\bigr).
\]

\begin{Def}\label{def:self-associatedpoints}
The configuration $\Gamma_{\mathbf p}$ is called \emph{self-associated} if $\dim\operatorname{coker}(\operatorname{ev}_{2,\mathbf p})=1$.
\end{Def}

Since the target has dimension $m$, the configuration is self-associated precisely when $\operatorname{rank}(\operatorname{ev}_{2,\mathbf p})=m-1$. In linear general position this is equivalent to projective equivalence with its Gale transform, compatibly with the natural labeling \cite[\S7]{EP00}. Let $Z_n\subset U_n$ be the reduced locus of self-associated configurations. If $\operatorname{pr}_i:U_n\to\P(V)$ denotes the $i$th projection, the evaluation maps assemble into a morphism
\[
\H^0\bigl(\P(V),\mathcal O_{\P(V)}(2)\bigr)\otimes\mathcal O_{U_n}
\longrightarrow
\bigoplus_{i=1}^{m}\operatorname{pr}_i^*\mathcal O_{\P(V)}(2),
\]
and $Z_n$ is the reduced determinantal locus where this morphism has rank at most $m-1$.

In fact the rank is exactly $m-1$ on $Z_n$. Indeed, every $2n+1$ points in linear general position impose independent conditions on quadrics. To see this, fix one of the points and divide the remaining $2n$ points into two sets of $n$. The product of the equations of the hyperplanes spanned by these two sets vanishes at all the remaining points and not at the distinguished one.

The diagonal action of $\PGL(V)$ preserves $Z_n$. We define the moduli space of ordered self-associated configurations by
\[
\SA_n^{\mathrm{ord}}
:=
Z_n/\PGL(V).
\]
This is a geometric quotient because one may normalize the first $n+2$ points to a fixed ordered projective frame, and such a normalization is unique because an ordered projective frame has trivial stabilizer.

The symmetric group $\mathfrak S_m$ acts on $\SA_n^{\mathrm{ord}}$ by permuting the labels.

\begin{Def}
The moduli space of unordered self-associated configurations is
\[
\SA_n
:=
\SA_n^{\mathrm{ord}}/\mathfrak S_m
=
Z_n/\bigl(\PGL(V)\times\mathfrak S_m\bigr).
\]
\end{Def}

Thus the closed points of $\SA_n$ are projective-equivalence classes of reduced self-associated configurations of $2n+2$ points in $\P^n$ in linear general position, without a chosen ordering. We regard $\SA_n$ as a coarse moduli space, since an unordered configuration may have nontrivial projective automorphisms.

The classical description recalled in \cite[Corollary~8.4]{EP00} shows that $\SA_n^{\mathrm{ord}}$ is irreducible and rational of dimension $\binom{n+1}{2}$. Consequently, $\SA_n$ is irreducible and unirational of the same dimension.

We will also use the skew-symmetric normal form. Writing $r=n+1$, a general ordered self-associated configuration is projectively equivalent to the configuration given by the columns of
\[
\bigl(I_r+S\mid I_r-S\bigr),
\qquad
S^{\mathsf t}=-S.
\]
Since the space of skew-symmetric $r\times r$ matrices has dimension $r(r-1)/2=\binom{n+1}{2}$, restricting to the open locus where the columns are in linear general position gives a dominant rational parametrization of $\SA_n^{\mathrm{ord}}$, and hence of $\SA_n$ \cite[\S4.2]{Stevens2026}.

Finally, for $g\geq3$, a general hyperplane section of a smooth non-hyperelliptic canonical curve is a reduced self-associated configuration in $\P^{g-2}$ \cite[\S7]{EP00}. Hence the construction recalled in the introduction defines the rational map
\[
\eta_g:\P(\E_g)\dashrightarrow\SA_{g-2},
\qquad
(C,H)\longmapsto[C\cap H].    
\]
We will study this map in genera $8$ to $11$ in the rest of the paper.

\section{Graded universality and uniqueness of liftings}
\label{sec:uniqueness}

In this section we recall the definitions and results from graded deformation theory needed in the proofs. We begin with first-order deformations and the grading on their tangent space, and then explain how negative deformations give uniqueness of projective liftings.

The main ingredients are Pinkham's theory of equivariant deformations \cite{Pinkham1974,Pinkham1978} and Looijenga's universality theorem for the negative part \cite[Appendix, Theorem~A.2]{Looijenga1984}. We state the results in the form needed here. For further background, we refer to \cite[\S\S2.2--2.4, \S3.1]{Sernesi2006} and \cite[Chs.~1, 3, 5, 6]{Stevens2003}.

\subsection*{First-order deformations and weights}

A \emph{deformation} of an affine scheme $C$ over a pointed base $(S,0)$ is a flat morphism $\pi:\mathcal C\to S$ together with an identification $\mathcal C_0\simeq C$. This identification is called a \emph{marking}. Isomorphisms of marked deformations respect these identifications and hence induce the identity on $C$.

A first-order deformation has base $\Spec\C[\varepsilon]/(\varepsilon^2)$. The isomorphism classes of marked first-order deformations form a vector space, denoted by $T^1_C$. If $C=\Spec A$, where $A=P/I$ and $P=\C[x_1,\ldots,x_N]$, there is an exact sequence
\begin{equation}\label{eq:T1-presentation}
\Der_\C(P,A)\longrightarrow\Hom_A(I/I^2,A)
\longrightarrow T^1_C\longrightarrow0.
\end{equation}
Here $\Der_\C(P,A)$ is the space of $\C$-linear derivations from $P$ to $A$. The middle term describes perturbations of the equations compatible with their relations, and the first map sends a derivation $D$ to $f\mapsto D(f)$. Thus $T^1_C$ records compatible perturbations modulo infinitesimal changes of coordinates.

A tangent vector $v\in T_0S$ is a morphism $\Spec\C[\varepsilon]/(\varepsilon^2)\to S$ supported at $0$. Pulling back a deformation $\pi$ along these morphisms defines its \emph{Kodaira--Spencer map}
\[
\kappa_\pi:T_0S\longrightarrow T^1_C.
\]
This map records which first-order deformations are produced by varying the parameters of the family.

Throughout this section, $A=\bigoplus_{d\geq0}A_d$ is a reduced, finitely generated graded $\C$-algebra with $A_0=\C$, and the vertex $0\in C:=\Spec A$ is its unique singular point. The vertex corresponds to the homogeneous maximal ideal $A_{>0}=\bigoplus_{d>0}A_d$. The grading defines a \emph{good} $\Gm$-action since all nonconstant homogeneous functions have positive weight, and the action contracts $C$ to its vertex. Since the singularity is isolated, $T^1_C$ is finite-dimensional.

Choosing homogeneous generators of $A$ makes \cref{eq:T1-presentation} a sequence of graded modules. A map of degree $j$ sends an equation of degree $d$ to an element of degree $d+j$. We therefore have
\[
T^1_C=\bigoplus_{j\in\Z}T^1_C(j),
\qquad
T^1_C(<0):=\bigoplus_{j<0}T^1_C(j).
\]
For example, a compatible first-order perturbation $f+\varepsilon g$, with $\deg f=d$ and $\deg g=d-a$, has deformation degree $-a$. To keep the equation homogeneous, the parameter $\varepsilon$ must have weight $a$. Thus negative deformation degrees correspond to positive parameter weights, following the convention given in \cite[(2.9)]{Pinkham1974}.

\subsection*{Negative universality}

We consider marked deformations with good $\Gm$-action. These are equivariant flat morphisms $\mathcal C\to S$ of affine schemes of finite type, where the coordinate rings of both $S$ and $\mathcal C$ are nonnegatively graded with degree-zero part $\C$, and the marking is homogeneous. A morphism between two such families is an equivariant Cartesian diagram preserving the marking. 

We recall the terminology used below. Versality means that deformations are obtained by pullback from the given family and that a choice of classifying map can be extended when a deformation is extended over a larger infinitesimal base. A versal family is \emph{miniversal} if its Kodaira--Spencer map is an isomorphism onto the tangent space of the deformation problem. A \emph{universal} family has a unique classifying morphism from every family in the category. The following theorem gives this stronger statement for negative deformations.

\begin{Thm}[Pinkham--Looijenga]\label[Thm]{thm:negative-universal}
Under the preceding hypotheses, $C$ has a marked algebraic negative miniversal deformation
\[
\mathcal U^-_C\longrightarrow S^-_C
\]
with good $\Gm$-action, whose Kodaira--Spencer map identifies $T_0S^-_C$ with $T^1_C(<0)$. This family is universal. That is, every marked deformation with good $\Gm$-action admits a unique morphism of marked equivariant families to it.
\end{Thm}

\begin{proof}
Pinkham's equivariant construction gives the negative miniversal deformation \cite{Pinkham1974,Pinkham1978}. The construction initially takes place over a formal base, but equivariance allows the defining equations to be chosen homogeneous. Indeed, on the negative base, the deformation parameters have positive weights, and also the coordinate variables. There are only finitely many monomials of any fixed weight, so these homogeneous equations are polynomials. Therefore the equations define an algebraic family. Universality in the stated category follows from \cite[Appendix, Theorem~A.2]{Looijenga1984}.
\end{proof}

If $f:S\to S^-_C$ is the classifying map of $\pi:\mathcal C\to S$, then
\[
\mathcal C\simeq\mathcal U^-_C\times_{S^-_C}S,
\qquad
\kappa_\pi=\kappa_{\mathcal U^-_C}\circ d_0f.
\]
If $f$ is the constant map to the vertex, this pullback is the product $C\times S\to S$, called the \emph{trivial deformation}. Two negative miniversal families are isomorphic as marked graded families after an equivariant isomorphism of their bases.

\begin{Rem}\label[Rem]{rem:central-object}
For a point configuration $\Gamma$, the object being deformed is its graded affine cone $C_\Gamma=\Spec R_\Gamma$. The projective configuration is recovered as $\operatorname{Proj}R_\Gamma$, and the marking fixes the identification of the central cone. The theorem requires reducedness but not normality, so it applies to the cones over reduced point configurations used below.
\end{Rem}

Let $S^-_C=\Spec B$ and $\mathfrak m=B_{>0}$. The cotangent space at the vertex is $\mathfrak m/\mathfrak m^2$, and
\[
T_0S^-_C=(\mathfrak m/\mathfrak m^2)^\vee.
\]
Homogeneous lifts of a basis of $\mathfrak m/\mathfrak m^2$ form a minimal set of algebra generators of $B$. A generator corresponding to a deformation in $T^1_C(-a)$ has weight $a$. In particular, if the negative tangent space is concentrated in degree $-1$, all these generators have weight one.

\begin{Lem}\label{lem:linear-base-criterion}
Suppose $T^1_C(<0)=T^1_C(-1)$ has dimension $r$. Let $\mathcal Y\to\A^r$ be a marked deformation with good $\Gm$-action, all base coordinates having weight one. If its Kodaira--Spencer map is an isomorphism, this family is the negative universal deformation.
\end{Lem}

\begin{proof}
Since the negative base has a homogeneous presentation
\[
B=\C[z_1,\ldots,z_r]/I,
\qquad \deg z_i=1,
\]
where $I$ contains no linear forms by hypothesis, then by \cref{thm:negative-universal}, the given family is induced by a graded homomorphism
\[
B\longrightarrow\C[t_1,\ldots,t_r].
\]
The $z_i$ map to linear forms in the $t_j$. Their coefficient matrix is invertible because the classifying map has invertible differential. Thus the composite $\C[z_1,\ldots,z_r]\to\C[t_1,\ldots,t_r]$ is an isomorphism. It factors through $B$, so $I=0$, and the classifying map is an isomorphism.
\end{proof}

\begin{Rem}\label[Rem]{rem:lower-negative-role}
The vanishing $T^1_C(j)=0$ for $j\leq-2$ ensures that a graded classifying map from an affine space with weight-one coordinates is determined by its differential. In particular, zero differential forces the map to be constant and the induced deformation to be trivial. The vanishing alone does not say that the negative base is smooth.
\end{Rem}

\subsection*{Deformations and projections}
In the applications below, a hat denotes the affine cone over a projective scheme in its given embedding. Let $X\subset\P(H)$ be a nondegenerate projective variety with homogeneous coordinate ring $A_X$, so that $\widehat X=\Spec A_X$. For a subspace $W\subset H$, let $Y=X\cap\P(W)$ be the scheme-theoretic linear section and set
\[
K_W=W^\perp=(H/W)^\vee\subset H^\vee,
\qquad J_W=K_WA_X,
\qquad r=\dim(H/W).
\]
The quotient $H\to H/W$ restricts to a morphism
\[
\pi_W:\widehat X\longrightarrow H/W.
\]
The fiber of $\pi_W$ over $a\in H/W$ is the intersection of $\widehat X$ with the affine space $h+W$, where $h\in H$ is any representative of $a$. The section through the vertex is the central fiber, and translating the cutting space provides the deformation parameters. In the hyperplane case, this is the affine version of Pinkham's construction of ``sweeping out the cone'' \cite[Remark~7.6(iii)]{Pinkham1974}.

Choosing a basis $\ell_1,\ldots,\ell_r$ of $K_W$ gives coordinates $t_1,\ldots,t_r$ on $H/W$. In these coordinates the pullback on coordinate rings is
\[
\pi_W^*\colon\C[t_1,\ldots,t_r]\longrightarrow A_X, \qquad t_i\longmapsto\ell_i.
\]
Thus $\pi_W^{-1}(a)$ is cut out on $\widehat X$ by $\ell_i=a_i$, where $a=(a_1,\ldots,a_r)$. In particular, the central fiber is $\Spec(A_X/J_W)$.

We first give a sufficient condition for this central fiber to be the affine cone $\widehat Y$. Recall that $\ell_1,\ldots,\ell_r$ is a \emph{regular sequence} if each $\ell_i$ is a non-zero-divisor modulo its predecessors and the final quotient is nonzero.

\begin{Lem}\label[Lem]{lem:linear-section-coordinate-ring}
Suppose that $A_X$ is Cohen--Macaulay and that the scheme-theoretic intersection $Y=X\cap\P(W)$ is nonempty, with $\dim Y=\dim X-r$. Then any basis $\ell_1,\ldots,\ell_r$ of $K_W$ forms a regular sequence in $A_X$, and
\[
A_Y\simeq A_X/J_W.
\]
In particular, the central fiber of $\pi_W$ is the affine cone $\widehat Y$.
\end{Lem}

\begin{proof}
Set $B=A_X/J_W$. The dimension hypothesis gives
\[
\dim B=\dim Y+1=\dim A_X-r.
\]
The Cohen--Macaulay property therefore implies that $\ell_1,\ldots,\ell_r$ is a regular sequence and that $B$ is Cohen--Macaulay \cite[Lemma~10.104.2]{StacksProject}. Since $\dim B\geq 1$, its depth at the irrelevant ideal is positive. Thus no nonzero element of $B$ is annihilated by a power of that ideal. Consequently, $J_W\subset A_X$ is saturated, so $B$ is the homogeneous coordinate ring of $Y$.
\end{proof}

The regular-sequence condition also ensures that the projection is flat, as the following lemma shows. Together, these two lemmas imply that a nonempty linear section of the expected codimension of an arithmetically Cohen--Macaulay variety gives a deformation of the affine cone over that section.

\begin{Lem}\label[Lem]{lem:graded-flatness}
If $\ell_1,\ldots,\ell_r$ is a regular sequence in $A_X$, the projection $\pi_W$ is flat over all of $H/W$.
\end{Lem}

\begin{proof}
$A_X$ is a nonnegatively graded module over $Q=\C[t_1,\ldots,t_r]$ via $t_i\mapsto\ell_i$, with $\deg t_i=1$. By assumption, $t_1,\ldots,t_r$ is an $A_X$-regular sequence. The graded freeness criterion \cite[p.~113, Lemma]{Hochster2020} therefore implies that $A_X$ is free over $Q$. Hence $\pi_W$ is flat.
\end{proof}

If the central cone is reduced with an isolated singular vertex, the flat projection $\pi_W$ defines a marked deformation in the category of \cref{thm:negative-universal}, with all base coordinates of weight one. We will prove its universality by computing the negative tangent space and the Kodaira--Spencer map, then applying \cref{lem:linear-base-criterion}.

This provides the link between deformation theory and projective reconstruction. Once two projection families are known to be negative universal, an identification of their central fibers yields a graded isomorphism between the coordinate rings of their total spaces. Since these rings are generated in degree one, this isomorphism induces an ambient linear transformation, whose projectivization identifies the corresponding projective varieties and their distinguished linear sections.

\begin{Lem}\label[Lem]{lem:unique}
Let $W,W'\subset H$ give nondegenerate linear sections whose cones are reduced and have an isolated singular vertex. Suppose the associated projections of $\widehat X$ are negative miniversal deformations. Then every projective equivalence between the two sections extends to a projective automorphism of $X$ that maps $\P(W)$ onto $\P(W')$.
\end{Lem}

\begin{proof}
Let $\alpha:X\cap\P(W)\to X\cap\P(W')$ be the projective equivalence between the two sections. Choose a linear lift $\widetilde\alpha:W\to W'$ of $\alpha$. The induced cone isomorphism marks both families by the same central cone. By \cref{thm:negative-universal}, the families are isomorphic after an equivariant isomorphism of their bases. The pullback on total coordinate rings is therefore a graded automorphism
\[
\psi:A_X\longrightarrow A_X,
\qquad \psi(J_{W'})=J_W,
\]
whose reduction is the pullback induced by $\widetilde\alpha$.

Since $X\subset\P(H)$ is nondegenerate, we have $(A_X)_1=H^\vee$. The degree-one parts of $J_W$ and $J_{W'}$ are $K_W$ and $K_{W'}$, respectively. Thus $\psi$ induces a linear automorphism
\[
\psi_1:H^\vee\longrightarrow H^\vee,
\qquad \psi_1(K_{W'})=K_W.
\]
Let $F=\psi_1^\vee:H\to H$ be its dual.

Let $I_X\subset\Sym(H^\vee)$ be the homogeneous ideal of $X$. Since $A_X=\Sym(H^\vee)/I_X$ is generated in degree one, the automorphism $\Sym(\psi_1)$ induces $\psi$ and preserves $I_X$. Therefore $F$ preserves $\widehat X$ and its projectivization restricts to a projective automorphism of $X$.

Moreover, $W$ and $W'$ are the annihilators of $K_W$ and $K_{W'}$, so $\psi_1(K_{W'})=K_W$ implies $F(W)=W'$. The induced map on the degree-one quotients
\[
H^\vee/K_{W'}\longrightarrow H^\vee/K_W
\]
is $\widetilde\alpha^*:(W')^\vee\to W^\vee$, by compatibility with the central markings. Hence $F|_W=\widetilde\alpha$, and the projectivization of $F$ extends $\alpha$.
\end{proof}
The same argument applies when the total projective varieties are different. Following L'vovsky  \cite{Lvovsky1992I,Lvovsky1992II}, a \emph{one-step extension} of $\Gamma\subset\P(U)$ is a projective scheme $Y\subset\P(V)$, together with a hyperplane inclusion $U\subset V$, such that $Y\cap\P(U)=\Gamma$ scheme-theoretically and $\Gamma$ is an effective Cartier divisor on $Y$. The distinguished section is part of the data.

\begin{Lem}\label[Lem]{lem:unique-extension}
Let $\Gamma\subset\P(U)$ be nondegenerate and have a reduced affine cone with an isolated singular vertex. For $i=1,2$, let $Y_i\subset\P(U_i)$ be nondegenerate projective schemes, where $U\subset U_i$ is a hyperplane and $Y_i\cap\P(U)=\Gamma$ scheme-theoretically. We let
\[
A_i=\C[\widehat Y_i],
\qquad L_i=(U_i/U)^\vee\subset U_i^\vee,
\]
and assume that $A_i/L_iA_i$ is the homogeneous coordinate ring of $\Gamma$. If the projections $\widehat Y_i\to U_i/U$ are marked negative miniversal deformations, every prescribed projective identification of the central sections extends to a projective equivalence of pairs
\[
(Y_1,\P(U)\subset\P(U_1))\simeq
(Y_2,\P(U)\subset\P(U_2)).
\]
\end{Lem}
\begin{proof}
We follow the proof of \cref{lem:unique}, with the coordinate rings $A_1,A_2$ in place of $A_X$ and the ideals $L_1A_1,L_2A_2$ of the central fiber in place of $J_W,J_{W'}$. After the same choice of linear lift and central markings, universality gives a graded isomorphism
\[
\psi:A_2\longrightarrow A_1,
\qquad \psi(L_2A_2)=L_1A_1,
\]
whose reduction is the pullback.

The degree-one part is now an isomorphism $U_2^\vee\to U_1^\vee$ that maps $L_2$ onto $L_1$. As in \cref{lem:unique}, its dual $F:U_1\to U_2$ identifies the embedded cones and maps the distinguished copy of $U$ onto itself. Compatibility with the central markings ensures that the projectivization of $F$ extends the prescribed identification of $\Gamma$. Thus it gives the required equivalence of pairs.
\end{proof}

We apply the preceding results to the cone over a canonical curve. Recall the Gauss--Wahl map \cite{Wahl1987}, which for a smooth non-hyperelliptic curve $C$, is the map
\[
\Phi_C:\bigwedge^2\H^0(C,K_C)\longrightarrow \H^0(C,K_C^{\otimes3}),
\]
given locally by $\Phi_C(f\,dz\wedge g\,dz)=(fg'-gf')(dz)^3$. Its relevance to extension problems comes from the identification
\begin{equation}\label{eq:Wahl-T1}
T^1_{\widehat{C}}(-1)\simeq\operatorname{Coker}(\Phi_C)^\vee
\end{equation}
of \cite[Corollary~1.6]{Wahl1997}. Thus the dual cokernel of $\Phi_C$ parametrizes the first-order deformations of the affine cone that can arise from surface extensions. The preceding results show when such a first-order datum determines the extension uniquely.

\begin{Prop}\label{prop:K3-fixed-direction}
Let $C\subset\P^{g-1}$ be a smooth non-hyperelliptic canonical curve, and assume that
\[
T^1_{\widehat{C}}(j)=0\qquad\text{for all }j\leq-2.
\]
Every smooth K3 extension $C\subset S\subset\P^g$, embedded by the complete linear system of its polarization, determines a nonzero first-order class, well defined up to scalar,
\[
[v_S]\in\P\bigl(T^1_{\widehat{C}}(-1)\bigr).
\]
If two such extensions determine the same class, they are projectively equivalent by a transformation restricting to the identity on $C$.
\end{Prop}

\begin{proof}
Let $t$ be a linear equation cutting out $C$ on $S$. Since the embedding of $S$ is arithmetically Cohen--Macaulay, \cref{lem:linear-section-coordinate-ring,lem:graded-flatness} give a marked flat projection $\widehat S\to\A^1_t$ with central fiber $\widehat{C}$. By \cref{thm:negative-universal}, this family has an equivariant classifying map $f_S:\A^1\to S^-_{\widehat{C}}$.

Set $V=T^1_{\widehat{C}}(-1)$. The vanishing assumption gives a homogeneous embedding $S^-_{\widehat{C}}\subset V$ with weight-one coordinates. As explained in \cref{rem:lower-negative-role}, the classifying map is determined by its differential and has the form
\[
f_S(t)=tv_S,\qquad v_S=\kappa_{\pi_S}\left(\frac{\partial}{\partial t}\right).
\]
If $v_S=0$, the family is trivial, so its total coordinate ring is $R_C[t]$. Its projectivization is then the projective cone over $C$, contradicting the smoothness of $S$. Rescaling $t$ also rescales $v_S$, so $[v_S]$ is well defined.

If two extensions give the same projective class, rescaling one parameter makes their classifying maps equal. By \cref{thm:negative-universal}, both families are isomorphic to the same pullback of the universal family. This gives a graded isomorphism of their total coordinate rings inducing the identity on $R_C$. Taking degree one, dualizing, and projectivizing, as in the proof of \cref{lem:unique-extension}, gives the required projective equivalence fixing $C$.
\end{proof}

\begin{Cor}\label{cor:corank-one-uniqueness}
Let $C\subset\P^{g-1}$ be a smooth non-hyperelliptic canonical curve. Suppose that $\Phi_C$ has corank one and that
\[
T^1_{\widehat{C}}(j)=0\qquad\text{for all }j\leq-2.
\]
Then a smooth K3 extension of $C$, embedded by the complete linear system of its polarization, is unique up to projective equivalence fixing $C$, provided that such an extension exists.
\end{Cor}

\begin{proof}
By \cref{eq:Wahl-T1}, the vector space $T^1_{\widehat{C}}(-1)$ is one-dimensional. Every smooth K3 extension therefore determines the same projective first-order class, and \cref{prop:K3-fixed-direction} applies.
\end{proof}

\cref{prop:K3-fixed-direction} gives uniqueness once the curve $C$ and the projective first-order class $[v_S]$ are fixed. If $\Phi_C$ has corank one, there is only one possible projective class, so \cref{cor:corank-one-uniqueness} gives uniqueness from $C$ alone, provided that a smooth K3 extension exists.

\begin{Rem}\label[Rem]{rem:ribbon-normal-bundle}
For an extension $C\subset S$, the first-order datum is represented geometrically by the ribbon $2C\subset S$, defined by the square of the ideal of $C$. Write $R_C$ for the homogeneous coordinate ring of $C$. For $j\leq-2$, projective normality and the affine presentation of $T^1$ give $T^1_{\widehat{C}}(j)\simeq \H^0(C,N_{C/\P^{g-1}}(j))$, since the ambient derivation term $(R_C)_{j+1}^{\oplus g}$ vanishes. In particular, the space $\H^0(C,N_{C/\P^{g-1}}(-2))$ measuring the ambiguity in extending a fixed ribbon in \cite[Remark~4.8 and \S4.9]{CilibertoDedieuSernesi2020} is precisely $T^1_{\widehat{C}}(-2)$. When $\operatorname{Cliff}(C)>2$, \cite[Lemma~3.6 and the following discussion]{CilibertoDedieuSernesi2020} gives the vanishing for every $j\leq-2$. For a smooth K3 extension, \cref{prop:K3-fixed-direction} gives uniqueness for the prescribed class through the negative universal deformation.

In higher corank, several first-order directions may occur. For a given direction to yield a smooth K3 extension, the corresponding line must lie in the negative universal base and the resulting projective extension must be smooth.
\end{Rem}

\subsection*{Tangent spaces of hyperplane sections}

We finish this section with a bound for the first-order deformation space of a hyperplane section under vanishing assumptions on the cotangent cohomology of the original affine cone. We will apply this bound to canonical curves in genera $9$ through $11$.

For a finitely generated graded $\C$-algebra $R$ and a graded $R$-module $M$, write
\[
T^i(R/\C;M):=\Ext^i_R(\mathbb L_{R/\C},M),
\]
where $\mathbb L_{R/\C}$ is the cotangent complex. These groups carry an internal grading. We write $T^i_R=T^i(R/\C;R)$ and denote its degree-$j$ part by $T^i_R(j)$. As above, $T^1_R$ is the space of first-order deformations of $\Spec R$, while $T^2_R$ is an obstruction space. For background on the first and second cotangent modules see \cite[\S\S1.1, 3.1]{Sernesi2006}. For a graded module $M$, we use the shift convention $M(a)_j=M_{j+a}$.

We use the following form of the Zariski--Jacobi exact sequence as in \cite[\S2.1, p.~165]{AltmannStevens1999} and \cite[\S2.3, (2.3.5)]{LichtenbaumSchlessinger1967}.

\begin{Lem}\label[Lem]{lem:zariski-jacobi}
Let $R$ be a finitely generated graded $\C$-algebra, let $J\subset R$ be a homogeneous ideal generated by a regular sequence, and set $B=R/J$. There is an exact sequence of graded $B$-modules
\[
\begin{aligned}
0\longrightarrow\Der_\C(B,B)&\longrightarrow\Der_\C(R,B)\longrightarrow\Hom_B(J/J^2,B)\\
&\xrightarrow{\partial}T^1(B/\C;B)\longrightarrow T^1(R/\C;B)\longrightarrow0.
\end{aligned}
\]
The map from $\Der_\C(R,B)$ sends a derivation $\delta$ to the homomorphism $[f]\mapsto\delta(f)$ on $J/J^2$.
\end{Lem}

\begin{proof}
For a composition of ring maps $\C\to R\to B$, Lichtenbaum--Schlessinger \cite[\S2.3, (2.3.5)]{LichtenbaumSchlessinger1967} establish the exact sequence
\[
\begin{aligned}
0\longrightarrow T^0(B/R;B)&\longrightarrow\Der_\C(B,B)\longrightarrow\Der_\C(R,B)\\
&\longrightarrow T^1(B/R;B)\longrightarrow T^1(B/\C;B)\\
&\longrightarrow T^1(R/\C;B)\longrightarrow T^2(B/R;B),
\end{aligned}
\]
We compute the relative terms for the quotient $B=R/J$. Since $J$ is generated by a regular sequence, its conormal module $J/J^2$ is free over $B$, and \cite[Tag~08SJ]{StacksProject} gives
\[
\mathbb L_{B/R}\simeq(J/J^2)[1].
\]
Here $[1]$ places the conormal module in cohomological degree $-1$. Consequently,
\[
T^0(B/R;B)=T^2(B/R;B)=0,
\qquad
T^1(B/R;B)\simeq\Hom_B(J/J^2,B).
\]
These identifications give the exact sequence in the statement.

The map from $\Der_\C(R,B)$ to $\Hom_B(J/J^2,B)$ is induced by the conormal differential
\[
J/J^2\longrightarrow\Omega_{R/\C}\otimes_R B,
\qquad [f]\longmapsto df\otimes1.
\]
It therefore sends $\delta$ to $[f]\mapsto\delta(f)$. All maps preserve the internal grading.
\end{proof}

Let $\ell\in R_1$ be a non-zero-divisor and set $B=R/(\ell)$. We use the same notation $T^i_B=T^i(B/\C;B)$ for $B$. The comparison between the deformation spaces of $R$ and $B$ passes through the groups $T^i(R/\C;B)$.

First, the short exact sequence of coefficients
\[
0\longrightarrow R(-1)\xrightarrow{\cdot\ell}R\longrightarrow B\longrightarrow0
\]
induces a long exact sequence for the functors $\Ext^i_R(\mathbb L_{R/\C},-)$, cf. \cite[\S2.3, (2.3.6)]{LichtenbaumSchlessinger1967}. The part we need is
\[
\begin{aligned}
T^1(R/\C;R)(-1)&\xrightarrow{\cdot\ell}T^1(R/\C;R)\longrightarrow T^1(R/\C;B)\\
&\longrightarrow T^2(R/\C;R)(-1)\xrightarrow{\cdot\ell}T^2(R/\C;R).
\end{aligned}
\]

The second comparison concerns the quotient map $R\to B$. We state explicitly the case of the cotangent-cohomology exact sequence, named the Zariski–Jacobi exact sequence in cotangent cohomology \cite[\S2.1, p.~165]{AltmannStevens1999}, that we will use.

\begin{Lem}[{\cite[\S2.3, (2.3.5)]{LichtenbaumSchlessinger1967}}]\label[Lem]{lem:hyperplane-cotangent-sequence}
Let $R$ be a finitely generated graded $\C$-algebra, let $\ell\in R_1$ be a non-zero-divisor, and set $B=R/(\ell)$. There is an exact sequence of graded $B$-modules
\[
\begin{aligned}
0\longrightarrow\Der_\C(B,B)&\longrightarrow\Der_\C(R,B)\xrightarrow{\delta\mapsto\delta(\ell)}B(1)\\
&\longrightarrow T^1_B\longrightarrow T^1(R/\C;B)\longrightarrow0.
\end{aligned}
\]
In particular, its degree-$j$ part gives
\[
B_{j+1}\longrightarrow T^1_B(j)\longrightarrow T^1(R/\C;B)_j\longrightarrow0.
\]
\end{Lem}

\begin{proof}
Since $\ell$ is a non-zero-divisor, the relative cotangent complex satisfies
\[
\mathbb L_{B/R}\simeq\bigl((\ell)/(\ell^2)\bigr)[1]\simeq B(-1)[1],
\]
see \cite[Tag~08SJ]{StacksProject}. Here $[1]$ places the module in cohomological degree $-1$, whereas $(-1)$ is the internal grading shift. Thus the relative groups
\[
T^i(B/R;B):=\Ext^i_B(\mathbb L_{B/R},B)
\]
satisfy
\[
T^1(B/R;B)\simeq B(1),\qquad T^i(B/R;B)=0\quad(i\neq1).
\]
These identifications reduce the exact sequence of cotangent cohomology associated with $\C\to R\to B$ (\cref{lem:zariski-jacobi}) to the sequence in the statement. The map from $\Der_\C(R,B)$ is restriction to $(\ell)/(\ell^2)$, so it sends $\delta$ to $\delta(\ell)$. All maps preserve the internal grading.
\end{proof}

The term $B(1)$ accounts for first-order changes of the equation $\ell=0$ inside the fixed scheme $\Spec R$. The coefficient sequence and \cref{lem:hyperplane-cotangent-sequence} now give the following bound.

\begin{Lem}\label[Lem]{lem:hyperplane-tangent-bound}
Let $R$ be a finitely generated standard graded $\C$-algebra with $R_0=\C$, let $\ell\in R_1$ be a non-zero-divisor, and set $B=R/(\ell)$. If
\[
T^1_R(j)=T^2_R(j)=0\qquad(j\leq-2),
\]
then
\[
T^1_B(j)=0\quad(j\leq-2),\qquad
\dim T^1_B(-1)\leq\dim T^1_R(-1)+1.
\]
\end{Lem}

\begin{proof}
For $j<0$, the coefficient sequence gives
\[
T^1_R(j)\longrightarrow T^1(R/\C;B)_j\longrightarrow T^2_R(j-1)=0.
\]
Thus the first map is surjective. In particular, we get
\[
T^1(R/\C;B)_j=0\quad(j\leq-2),\qquad
\dim T^1(R/\C;B)_{-1}\leq\dim T^1_R(-1).
\]
By \cref{lem:hyperplane-cotangent-sequence} we have:
\[
B_{j+1}\longrightarrow T^1_B(j)\longrightarrow T^1(R/\C;B)_j\longrightarrow0.
\]
For $j\leq-2$, both outer terms vanish, so $T^1_B(j)=0$. For $j=-1$, the first term is $B_0=\C$, which gives the stated dimension bound.
\end{proof}

\section{Genus Eight}
\label{sec:eight}

Let $V$ be a six-dimensional vector space, set $H=\bigwedge^2V$, and let $G=\Gr(2,V)\subset\P(H)$ be the Grassmannian embedded in $\P(H)$ via the Plücker embedding. For a general $W\in\Gr(7,H)$, the intersection $\Gamma=G\cap\P(W)$ consists of fourteen reduced self-associated points. We write $C=\widehat{\Gamma}$ for its affine cone. Let
\[
A:=\C[\widehat G] =\Sym(H^\vee)/I_G
\]
be the homogeneous coordinate ring of the affine cone $\widehat G\subset H$ over $G$, and we refer to $A$ as the \emph{Pl\"ucker algebra} (see \cite{ChristophersenIlten2017}). Let
\[
K:=W^\perp =\{\ell\in H^\vee\mid \ell|_W=0\} \simeq (H/W)^\vee
\]
be the annihilator of $W$. Since $\dim H=15$ and $\dim W=7$, one has $\dim K=8$. Let $J:=KA\subset A$ be the ideal generated by these eight linear forms and set
\[
B:=A/J,
\]
which the following proposition identifies with $\C[C]$.

\begin{Prop}\label[Prop]{prop:regular-section}
With the notation above, the ideal $J=KA\subset A$ is a complete-intersection ideal of codimension eight. In particular, any basis $\ell_1,\ldots,\ell_8$ of $K$ is an $A$-regular sequence, and the quotient projection
\[
\pi_W:\widehat G\longrightarrow H/W
\]
is flat, and its fibre over the origin is precisely $C$.
\end{Prop}

\begin{proof}
The Pl\"ucker algebra $A$ is Cohen--Macaulay, and the general section $\Gamma=G\cap\P(W)$ is nonempty of codimension eight in $G$. The assertions follow from \cref{lem:linear-section-coordinate-ring,lem:graded-flatness}.
\end{proof}

Our goal is to show that this projection already realizes the complete negative deformation space of $C$. In view of \cref{sec:uniqueness}, the essential point is therefore to compute $T^1_C(<0)$ and identify the Kodaira--Spencer map of $\pi_W$. We begin with the rigidity of the ambient cone, using the cotangent-cohomology notation introduced before \cref{lem:hyperplane-tangent-bound}.

\begin{Lem}
\label[Lem]{lem:coefficient}
One has $T^1(A/\C;B)=0$.
\end{Lem}

\begin{proof}
For the Pl\"ucker algebra of $\Gr(2,6)$ it is shown in \cite[Theorem~3.1]{ChristophersenIlten2017} that
\[
T^q(A/\C;A)=0\qquad(1\leq q\leq9).
\]
Since $J$ is a complete-intersection ideal in $A$, using \cite[Lemma~5.1]{ChristophersenIlten2017} we get $T^1(A/\C;B)=0$.
\end{proof}

After cutting the Grassmannian cone by the eight linear equations in $K$, \cref{lem:coefficient} implies that no first-order deformation comes from deforming the ambient Plücker algebra with coefficients in $B$. The negative deformations of $C$ will therefore come entirely from moving these linear equations. We next rule out possible infinitesimal automorphisms.

\begin{Lem}
\label[Lem]{lem:der}
For a general $W$, one has $\Der_\C(A,B)_{-1}=0$.
\end{Lem}
\begin{proof}
A derivation $D:A\to B$ of degree $-1$ is determined on $A_1=H^\vee$ by constants, hence by an element $h\in H$. The Pl\"ucker ideal is generated by the quadrics $q_\alpha(x)=\alpha(x\wedge x)$, with $\alpha\in(\bigwedge^4V)^\vee$, hence this constant derivation descends to $A$ precisely when $D_hq_\alpha|_W=0$ for every $\alpha\in(\bigwedge^4V)^\vee$. As $D_hq_\alpha(w)=2\alpha(w\wedge h)$, this is equivalent to $W\subset K_h$, where
\[
K_h:=\ker\bigl(\bigwedge^2V\xrightarrow{\,\wedge h\,}\bigwedge^4V\bigr).
\]
We will determine the dimension of $K_h$ in terms of the rank of $h$:
\begin{itemize}
    \item If $\rank h=2$, write $V=U\oplus Z$, with $\dim U=2$, $\dim Z=4$, and $h\in\bigwedge^2U$. If we wedge by $h$ this vanishes on $\bigwedge^2U\oplus(U\otimes Z)$ and is injective on $\bigwedge^2Z$, therefore $\dim K_h=9$.
    \item If $\rank h=4$, write $V=U\oplus Z$, with $\dim U=4$, $\dim Z=2$, and $h$ symplectic on $U$. On $\bigwedge^2U$, wedge multiplication has kernel of dimension $5$. On $U\otimes Z$ it is injective, since $h\wedge-:U\to\bigwedge^3U$ is an isomorphism, and it is nonzero on $\bigwedge^2Z$. These images lie in distinct summands of $\bigwedge^4V$, so $\dim K_h=5$.
    \item Finally, if $\rank h=6$, the symplectic Lefschetz isomorphism $\bigwedge^2V\to\bigwedge^4V$ gives $K_h=0$.
\end{itemize}
This shows that only rank two bivectors can have $K_h$ containing a seven-dimensional subspace. Projective rank two bivectors are parametrized by $\Gr(2,V)$, of dimension eight, and for fixed $h$ the seven dimensional planes contained in the nine dimensional space $K_h$ form $\Gr(7,9)$, of dimension fourteen. Hence the incidence locus of pairs $([h],W)$ with $W\subset K_h$ has dimension at most $8+14=22$, whereas $\dim\Gr(7,15)=56$. A general $W$ is therefore contained in no $K_h$ with $h\neq0$, proving the claim.
\end{proof}

We can now compute the complete negative tangent space.

\begin{Thm} \label[Thm]{thm:tangent8}
For a general $W$ there are canonical identifications
\[
T^1_C(-1)\simeq H/W,
\qquad
T^1_C(j)=0\quad\text{for every }j\leq-2.
\]
Under the first identification, the Kodaira--Spencer map of the projection $\pi_W:\widehat G\to H/W$ is the identity.
\end{Thm}

\begin{proof}
For the composition $\C\to A\to B$, the exact sequence in \cref{lem:zariski-jacobi} gives
\[
\Der_\C(A,B)\longrightarrow
\Hom_B(J/J^2,B)\longrightarrow
T^1_C\longrightarrow
T^1(A/\C;B)\longrightarrow0.
\]
The last zero follows from $T^2(B/A;B)=0$. Since $J$ is generated by an $A$-regular sequence of eight linear forms, one has $J/J^2\simeq B(-1)\otimes_\C K$, with the tensor factor $K$ placed in degree zero. Consequently, $\Hom_B(J/J^2,B)_j\simeq B_{j+1}\otimes K^\vee$.

By \cref{lem:coefficient}, the last term in  \cref{lem:zariski-jacobi} vanishes. If $j\leq-2$, then $B_{j+1}=0$, and hence $T^1_C(j)=0$. In degree $-1$, \cref{lem:der} gives $\Der_\C(A,B)_{-1}=0$, and therefore
\[
T^1_C(-1)\simeq K^\vee\simeq H/W.
\]
It remains only to identify the Kodaira--Spencer map. The projection $\widehat G\to H/W$ is defined by the eight linear forms spanning $K$. A tangent vector in $H/W\simeq K^\vee$ changes these equations by their corresponding constants. In the exact sequence  in \cref{lem:zariski-jacobi} this is exactly the map $K^\vee\to T^1_C(-1)$ above. Hence the Kodaira--Spencer map is the displayed isomorphism.
\end{proof}

\begin{Prop}\label[Prop]{prop:min8}
The projection $\pi_W:\widehat G\to H/W$ is the marked algebraic negative universal deformation of $C$. Its base is an affine space of dimension eight, and all parameters have weight one.
\end{Prop}
\begin{proof}
Flatness is \cref{prop:regular-section}. The Kodaira--Spencer isomorphism and the lower-degree vanishing are \cref{thm:tangent8}. To conclude apply \cref{lem:linear-base-criterion}.
\end{proof}

We can now apply the graded uniqueness principle of
\cref{sec:uniqueness}.

\begin{Thm} \label[Thm]{thm:pet8}
For general $W\in\Gr(7,\bigwedge^2V)$, the projective configuration $\Gamma=\P(W)\cap\Gr(2,V)$ determines the $\PGL(V)$-orbit of $W$. Consequently, Petrakiev's section map
\[
\Gr(7,\bigwedge^2V)/\SL(V)\dashrightarrow\SA_6
\]
is birational.
\end{Thm}
\begin{proof}
By \cref{prop:min8}, the projection family associated with a general section satisfies the hypothesis of \cref{lem:unique}. Thus two projectively equivalent general sections are carried to one another by a projective automorphism of $\Gr(2,V)$.

By Chow's Theorem the projective automorphism group of $\Gr(2,V)$ is $\PGL(V)$ \cite{Chow1949}. Hence the two seven-dimensional subspaces lie in the same $\PGL(V)$-orbit. Petrakiev proves that a general point of $\SA_6$ is a transverse Grassmannian section and that the resulting map is dominant and generically finite \cite{Petrakiev2009}. The uniqueness shows that the general fiber consists of a single orbit, and the section map is therefore birational.
\end{proof}

\begin{Cor}\label[Cor]{cor:SA6-M8}
Orthogonal linear section induces a birational correspondence
\[
\SA_6\dashrightarrow\cM_8,
\qquad
[\Gamma_W]\longmapsto
[\P(W^\perp)\cap\Gr(2,V^\vee)].
\]
The inverse sends a general genus $8$ curve $C$ to the naturally embedded Brill--Noether scheme $W^1_5(C)$.
\end{Cor}

\begin{proof}
By Petrakiev's theorem, a general point of $\SA_6$ is a transverse Grassmannian section, and \cref{thm:pet8} shows that the $\PGL(V)$-orbit of its linear space $W$ is uniquely determined. The orthogonal section is therefore well defined birationally.

Mukai's construction identifies a general canonical curve with the orthogonal linear section $\P(W^\perp)\cap\Gr(2,V^\vee)$. Moreover \cite[Theorem B]{Mukai1993} identifies the dual zero-dimensional Grassmannian section with $W^1_5(C)$, while \cite[Theorem C]{Mukai1993} gives the corresponding realization. The uniqueness of the Mukai rank two bundle in \cite[Theorem~A]{Mukai1993} makes the linear realization intrinsic to $C$ up to the ambient projective action, and the determinant map of that bundle defines the canonical linear section, and its orthogonal linear section gives the embedded $W^1_5(C)$. Here the embedding of $W^1_5(C)$ is this Mukai embedding. The abstract scheme alone does not specify a configuration. The two constructions are therefore inverse on dense open subsets.
\end{proof}

\section{Genus Nine}
\label{sec:nine}

Let $(E,\omega)$ be a six-dimensional symplectic vector space and set $H=\bigwedge^3_0E:=\ker(\bigwedge^3E\xrightarrow{\omega\lrcorner}E)$, we have that $\dim H=14$. We write $X=\LG(3,E)\subset\P(H)=\P^{13}$ for the Lagrangian Grassmannian in its Plücker embedding. It has dimension six and degree sixteen.

\begin{Lem}\label[Lem]{lem:linear-section-nine}
For a general $W\in\Gr(8,H)$, the intersection $\Gamma_W:=X\cap\P(W)$ consists of sixteen reduced self-associated points in $\P(W)\simeq\P^7$. Set $C_W=\widehat{\Gamma_W}$, $A_X=\C[\widehat X]$, and $B_W=\C[C_W]$. Then
\[
B_W\simeq A_X/(W^\perp),
\]
and any basis of $W^\perp$ forms a regular sequence of six linear forms in $A_X$. The Hilbert function of $B_W$ is
\begin{equation}\label{eq:HilbertFunctionBW}
\dim_\C(B_W)_m=
\begin{cases}
1,&m=0,\\
8,&m=1,\\
15,&m=2,\\
16,&m\geq3.
\end{cases}   
\end{equation}
Moreover, the quotient projection $\pi_W:\widehat X\to H/W$ is flat, with central fiber $C_W$.
\end{Lem}

\begin{proof}
Choose a general flag $W\subset U\subset H$ with $\dim W=8$ and $\dim U=9$. The section $D=X\cap\P(U)$ is a smooth canonical curve of genus $9$ \cite[Introduction]{Mukai2010}. Thus its general hyperplane section $\Gamma_W$ consists of sixteen reduced self-associated points in general linear position.

Since $A_X$ is Cohen--Macaulay and $\Gamma_W$ has the expected codimension, the assertions about the quotient, regular sequence, and flatness follow from \cref{lem:linear-section-coordinate-ring,lem:graded-flatness}.

By projective normality of the canonical embedding, the homogeneous coordinate ring of $D$ is $R_D=\bigoplus_{m\geq0}\H^0(D,mK_D)$. If $\ell$ cuts out $\Gamma_W$ on $D$, then $B_W\simeq R_D/(\ell)$, so
\[
\dim_\C(B_W)_m=\H^0(D,mK_D)-\H^0(D,(m-1)K_D)\qquad(m\geq1).
\]
Riemann--Roch gives $\H^0(D,K_D)=9$ and $\H^0(D,mK_D)=16m-8$ for $m\geq2$, yielding the stated Hilbert function.
\end{proof}

The deformation-theoretic inset we need here is slightly different from that of \cref{sec:eight}. The vanishing theorem for isotropic Grassmannians in \cite[Theorem~4.1]{ChristophersenIlten2017} explicitly excludes $\LG(3,6)$. We first show that the six projection directions give an injective Kodaira--Spencer map. An independent upper bound obtained from a general canonical curve then shows that these directions exhaust the negative tangent space, proving the negative-versality assertion in \cite[proof of Theorem~4.7]{Stevens2026}.

The representation $H=\bigwedge^3_0E$ carries an $\Sp(E)$-invariant symplectic form $\Omega$ induced by wedge product and is a special symplectic representation in the sense of \cite[Example~2.8]{SlupinskiStanton2015}. We write $A\cdot h$ for the natural action of $A\in\mathfrak{sp}(E)$ on $h\in H$. Using the nondegenerate trace pairing on $\mathfrak{sp}(E)$, we define the quadratic moment map $\mu:H\to\mathfrak{sp}(E)$ by
\[
\operatorname{tr}_E\bigl(\mu(h)A\bigr)=\Omega(A\cdot h,h),\qquad A\in\mathfrak{sp}(E).
\]
Its polarization is the symmetric bilinear map
\[
B_\mu(u,v):=\frac12\bigl(\mu(u+v)-\mu(u)-\mu(v)\bigr),
\]
which satisfies
\[
\operatorname{tr}_E\bigl(B_\mu(u,v)A\bigr)=\Omega(A\cdot u,v),\qquad d\mu_h(v)=2B_\mu(h,v).
\]
This normalization agrees up to a nonzero scalar with the quadratic covariant of \cite[\S2.1]{SlupinskiStanton2015}. Its zero locus is the cone of decomposable Lagrangian three-vectors \cite[Example~4.10]{SlupinskiStanton2015}, and its components span the twenty-one quadratic equations generating the homogeneous ideal of $\LG(3,E)$. The following lemma shows that there are no ambient constant derivations.

\begin{Lem}\label[Lem]{lem:der9}
For a general $W\in\Gr(8,H)$, one has $\Der_\C(A_X,B_W)_{-1}=0$.
\end{Lem}

\begin{proof}
A degree-$-1$ derivation is determined by a constant vector $h\in H$. Since the ideal of $\widehat X$ is generated by the components of $\mu$, it descends to $A_X$ precisely when $B_\mu(h,w)=0$ for every $w\in W$. The defining trace identity gives
\[
\ker B_\mu(h,-)=(\mathfrak{sp}(E)\cdot h)^{\perp_\Omega}.
\]
For $h\neq0$, the orbit tangent space $\mathfrak{sp}(E)\cdot h$ is coisotropic by \cite[Theorem~3.1]{SlupinskiStanton2015}. Its symplectic orthogonal therefore has dimension at most seven and cannot contain the eight-dimensional space $W$. Thus $h=0$.
\end{proof}

Exactly as in the genus $8$ computation, this immediately identifies the geometric quotient directions inside the abstract tangent space.

\begin{Cor}\label[Cor]{cor:KS9-injective}
For a general $W\in\Gr(8,H)$, the Kodaira--Spencer map of the projection $\pi_W:\widehat X\to H/W$, given as
\[
\kappa_{\pi_W}:H/W\longrightarrow T^1_{C_W}(-1),
\]
is injective.
\end{Cor}

\begin{proof}
Set $K_W=W^\perp$ and $J_W=K_WA_X$, so that $B_W=A_X/J_W$. The Zariski--Jacobi exact sequence for $\C\to A_X\to B_W$ gives
\[
\Der_\C(A_X,B_W)\longrightarrow
\Hom_{B_W}(J_W/J_W^2,B_W)
\xrightarrow{\partial}T^1_{C_W};
\]
see \cref{lem:zariski-jacobi} and \cite[\S2.3, (2.3.5)]{LichtenbaumSchlessinger1967}.

Choose a basis $\ell_1,\ldots,\ell_6$ of $K_W$. By \cref{lem:linear-section-nine}, these forms constitute an $A_X$-regular sequence. Hence $J_W/J_W^2$ is a free $B_W$-module with basis the classes of the $\ell_i$, all of degree one. Since $(B_W)_0=\C$, restriction to these generators gives the canonical identification
\[
\Hom_{B_W}(J_W/J_W^2,B_W)_{-1}
\simeq K_W^\vee\simeq H/W.
\]
Moreover, $\Der_\C(A_X,B_W)_{-1}=0$ by \cref{lem:der9}. Exactness therefore shows that
\[
\partial_{-1}:H/W\longrightarrow T^1_{C_W}(-1)
\]
is injective.

It remains to identify $\partial_{-1}$ with the Kodaira--Spencer map. A vector $v\in H/W$ corresponds to the homomorphism
\[
\varphi_v:J_W/J_W^2\longrightarrow B_W,
\qquad
[\ell_i]\longmapsto\ell_i(v).
\]
The associated first-order change of the defining equations has coordinate ring
\[
\frac{A_X[\varepsilon]}
{\bigl(\varepsilon^2,\ell_1-\varepsilon\ell_1(v),\ldots,\ell_6-\varepsilon\ell_6(v)\bigr)},
\qquad \deg\varepsilon=1.
\]
The connecting map sends $\varphi_v$ to the class of this algebra as an abstract first-order deformation of $B_W$. This algebra is precisely the pullback of $\pi_W$ along the tangent vector $v$. Thus
\[
\kappa_{\pi_W}(v)=\partial_{-1}(\varphi_v),
\]
and the injectivity of $\partial_{-1}$ proves the assertion.
\end{proof}

We next determine the dimension of the locus of Lagrangian sections. Write $D_9\subset\SA_7$ for the closure of the image of the section map $W\mapsto[\Gamma_W]$. Recall from \cref{sec:moduli-overview} that $\eta_9:\P(\E_9)\dashrightarrow\SA_7$ sends a pair $(D,L)$ consisting of a canonical curve and a hyperplane to $[D\cap L]$.

\begin{Lem}\label[Lem]{lem:dimension-image-nine}
One has
\[
D_9=\overline{\operatorname{Im}(\eta_9)},\qquad \dim D_9=27.
\]
\end{Lem}

\begin{proof}
A general canonical curve $D$ of genus $9$ is a transverse linear section $X\cap\P(U)$ with $\dim U=9$, by \cite[Theorem~A]{Mukai2010}. A general hyperplane section of $D$ is therefore $X\cap\P(W)$ for $W\subset U$ of dimension eight. Conversely, the variety of flags $W\subset U\subset H$ dominates $\Gr(8,H)$, so a general Lagrangian point section occurs in this way. This proves the equality of image closures.

Let $\Gamma=D\cap L$ be a general hyperplane section, where $L\simeq\P^7$. The Gauss--Wahl map of a general genus $9$ curve has corank five \cite[Table~2.14 and Theorem~2.15]{CilibertoLopezMiranda1998}. By \cite[Lemma~3.2]{CilibertoDedieuSernesi2020},
\[
\H^0\bigl(D,N_{D/\P^8}(-1)\bigr)=9+\operatorname{corank}\Phi_D=14.
\]
The space $\H^0(D,N_{D/\P^8}(-1))$ parametrizes first-order embedded deformations of $D$ fixing $\Gamma$. The projectivities of $\P^8$ fixing $L$ pointwise form a group of dimension nine, whose infinitesimal action is injective because $\H^0(D,T_D)=0$ by \cite[\S3.4]{CilibertoDedieuSernesi2020}. After ordering the points of $\Gamma$ and fixing a projective frame in $L$, the kernel of the differential of the ordered hyperplane-section map is therefore
\[
\H^0\bigl(D,N_{D/\P^8}(-1)\bigr)\big/\H^0\bigl(\P^8,T_{\P^8}(-1)\bigr),
\]
of dimension $5$. The ordered parameter space has dimension $32$, and forgetting the ordering is finite. Generic smoothness therefore gives
\[
\dim D_9=32-5=27.
\]
\end{proof}

We now obtain an upper bound on the negative tangent space from a general canonical curve containing the point section.

\begin{Rem}
The primitive cases $(r,g)=(1,9)$ and $(1,11)$ used here and in \cref{sec:eleven} are unaffected by the corrections in \cite{CilibertoLopezMiranda2021}. All numbered references to \cite{CilibertoLopezMiranda1998} refer to the published version.
\end{Rem}

\begin{Prop}\label[Prop]{prop:min9}
For general $W\in\Gr(8,H)$, the projection $\pi_W:\widehat X\to H/W$ is the marked algebraic negative universal deformation of $C_W$. Its base is an affine space of dimension six, with all parameters of weight one. In particular,
\[
T^1_{C_W}(-1)\simeq H/W,\qquad
T^1_{C_W}(j)=0\quad(j\leq-2).
\]
\end{Prop}

\begin{proof}
Choose a general flag $W\subset U\subset H$ with $\dim U=9$. Then $D=X\cap\P(U)$ is a general canonical curve of genus $9$, by \cite[Theorem~A]{Mukai2010}, and $\Gamma_W$ is its hyperplane section. The flag variety dominates both relevant Grassmannians, so this choice is available for general $W$. Write $R=\C[\widehat D]$ and $B=B_W=R/(\ell)$, where $\ell\in R_1$ is a non-zero-divisor, and set $T^i_R=T^i(R/\C;R)$.

For a general genus $9$ canonical curve, the Gaussian map has corank five, and the mixed Gaussian maps $\Phi(K_D,K_D^{\otimes m})$ are surjective for $m\geq2$ by \cite[Table~2.14, Theorem~2.15 and Proposition~2.22]{CilibertoLopezMiranda1998}. The identification with cotangent cohomology in \cite[Corollary~1.6]{Wahl1997} therefore gives
\[
\dim T^1_R(-1)=5,\qquad T^1_R(j)=0\quad(j\leq-2).
\]
Moreover, Wahl's vanishing theorem for a general canonical curve \cite[Corollary~5.7]{Wahl1997}, together with the same duality formula, gives
\[
T^2_R(j)\simeq
H^1\bigl(\P^8,\mathcal I_D^2(1-j)\bigr)^\vee=0
\qquad(j\leq-2).
\]

Applying \cref{lem:hyperplane-tangent-bound} to $B=B_W=R/(\ell)$ gives
\[
\dim T^1_B(-1)\leq6,\qquad T^1_B(j)=0\quad(j\leq-2).
\]
The injection of \cref{cor:KS9-injective} makes the bound an equality. Flatness and \cref{lem:linear-base-criterion} therefore identify the projection with the negative universal deformation.
\end{proof}

We can now apply the graded uniqueness principle of \cref{sec:uniqueness}.

\begin{Thm}[Petrakiev's conjecture in genus $9$]
\label[Thm]{thm:pet9}
The section map
\[
\Gr(8,\bigwedge^3_0E)/\Sp(E)\dashrightarrow\SA_7,
\qquad
W\longmapsto[X\cap\P(W)],
\]
is generically injective. Its image closure is a divisor in $\SA_7$. In particular, Petrakiev's conjecture on the uniqueness of Lagrangian liftings holds.
\end{Thm}

\begin{proof}
By \cref{prop:min9}, the projection family associated with a general Lagrangian section is the marked algebraic negative universal deformation of its affine cone. Hence the hypotheses of \cref{lem:unique} are satisfied.

Suppose that two general Lagrangian sections $\Gamma_W$ and $\Gamma_{W'}$ are projectively equivalent. By \cref{lem:unique}, the prescribed projective equivalence extends to a projective automorphism of the ambient homogeneous variety $X$. By Demazure's description of automorphisms of rational homogeneous varieties \cite{Demazure1977}, the projective automorphism group of $\LG(3,E)$ is $\mathrm{PSp}(E)$. Hence $W$ and $W'$ lie in the same $\Sp(E)$-orbit. The section map is therefore generically injective.

By \cref{lem:dimension-image-nine}, its image closure $D_9$ has dimension $27$, whereas $\dim\SA_7=28$ by \cite{Petrakiev2009}. Hence $D_9$ is a divisor in $\SA_7$.
\end{proof}

We denote by $\SA_n^\circ\subset\SA_n$ the open locus of configurations with trivial projective automorphism group.

\begin{Lem}\label{lem:automorphisms-sixteen}
A general point of $D_9$ lies in $\SA_7^\circ$. More precisely,
\[
\dim\bigl(\SA_7\setminus\SA_7^\circ\bigr)\leq26.
\]
\end{Lem}

\begin{proof}
Since $\dim D_9=27$ by \cref{lem:dimension-image-nine}, it suffices to prove that $\SA_7\setminus\SA_7^\circ$ has dimension at most $26$. We use the presentation
\[
\SA_7=Z_7/\bigl(\PGL(V)\times\mathfrak S_{16}\bigr),
\qquad \dim V=8.
\]

For $\mathbf p\in U_7$, the projective automorphism group of $\Gamma_{\mathbf p}$ acts faithfully on its sixteen points since any projectivity that fixes all the points fixes a projective frame and is therefore the identity. Thus this group is finite, and any nontrivial such group contains an element $\sigma$ of prime order $p\leq16$.

Choose a linear lift of $\sigma$ whose $p$-th power is the identity. Let $V_1,\ldots,V_s$ be its distinct eigenspaces and set $d_i=\dim V_i$. Then
\[
2\leq s\leq p,\qquad \sum_i d_i=8.
\]
Suppose that $f_i$ points of $\Gamma_{\mathbf p}$ lie in $\P(V_i)$ and that the other points form $c$ orbits of length $p$. Linear general position gives
\[
0\leq f_i\leq d_i,\qquad \sum_i f_i+pc=16.
\]
There are only finitely many possible primes, eigenvalue sets, multiplicities, and orbit counts.

Fix these data. The conjugacy class of $\sigma$ in $\PGL(V)$ has dimension $64-\sum_i d_i^2$. For a fixed $\sigma$, the fixed points contribute at most $\sum_i f_i(d_i-1)$ parameters, and each nonfixed orbit is determined by one representative in $\P(V)$, so contributes at most seven parameters. Hence the incidence locus of pairs $(\sigma,\mathbf p)$ with $\mathbf p\in Z_7$ has dimension at most
\[
64-\sum_i d_i^2+\sum_i f_i(d_i-1)+7c.
\]
The projective stabilizer of an ordered configuration is trivial, so passage to the quotient by $\PGL(V)$ subtracts $63$. The finite quotient by $\mathfrak S_{16}$ does not change dimension. Thus the corresponding locus in $\SA_7$ has dimension at most
\begin{equation}\label{eq:automorphism-dimension}
1-\sum_i d_i^2+\sum_i f_i(d_i-1)+7c.
\end{equation}

Suppose first that $p\geq3$. If $c\leq4$, the inequalities $f_i\leq d_i$ give
\[
\sum_i\bigl(d_i^2-f_i(d_i-1)\bigr)\geq\sum_i d_i=8,
\]
so \cref{eq:automorphism-dimension} is at most $1-8+28=21$. The only remaining possibility is $p=3$, $c=5$, and $\sum_i f_i=1$. Since $s\leq3$ and $\sum_i d_i=8$, we have $\sum_i d_i^2\geq22$. Also $\max_i d_i\leq7$, so the bound is at most
\[
1-22+6+35=20.
\]

Suppose now that $p=2$. Write the eigenspace dimensions as $d$ and $8-d$, with $1\leq d\leq4$, and their fixed-point counts as $a$ and $b$. Since $c=(16-a-b)/2$, the bound in \cref{eq:automorphism-dimension} becomes
\[
2d(8-d)-7+a\left(d-\frac92\right)+b\left(\frac72-d\right).
\]
For $d=1,2,3$, the coefficient of $a$ is negative and that of $b$ is positive. The inequalities $a\geq0$ and $b\leq8-d$ therefore give the respective upper bounds $49/2$, $26$, and $51/2$. For $d=4$, the expression is $25-(a+b)/2\leq25$. Thus it is at most $26$ in every case.

Since there are only finitely many cases, these bounds give $\dim(\SA_7\setminus\SA_7^\circ)\leq26$.
\end{proof}

\begin{Cor}\label[Cor]{cor:hodge-genus-nine}
Let $D_9\subset\SA_7$ be the divisor of \cref{thm:pet9}. Then
\[
D_9=\overline{\operatorname{Im}(\eta_9)},
\]
where $\eta_9:\P(\E_9)\dashrightarrow\SA_7$ is the canonical hyperplane-section map. Moreover, the general fiber of $\eta_9:\P(\E_9)\dashrightarrow D_9$ is birational to $\P^5$.
\end{Cor}

\begin{proof}
By \cite[Theorem~A]{Mukai2010}, a general canonical curve has the form $C=X\cap\P(U)$, where $X=\LG(3,E)\subset\P(\bigwedge^3_0E)$ and $\dim U=9$. A hyperplane section of $C$ is therefore $X\cap\P(W)$ for an eight-dimensional subspace $W\subset U$. Conversely, for a general $W$ and a general nine-dimensional $U\supset W$, the section $X\cap\P(U)$ is a smooth canonical curve of genus $9$. Mukai theorem \cite[Theorem~B]{Mukai2010} identifies the moduli of such pairs birationally with the corresponding flag quotient.

By \cref{thm:pet9}, the plane $W$ is recovered from the general configuration up to the ambient symplectic action. For a fixed $W$ the possible one-dimensional extensions $U/W\subset(\bigwedge^3_0E)/W$ form $\P((\bigwedge^3_0E)/W)\simeq\P^5$. By \cref{lem:automorphisms-sixteen}, the general configuration has trivial projective automorphism group. 

An automorphism of $X$ fixing $\P(W)$ pointwise can be lifted and rescaled to act identically on the marked central cone, therefore the restriction from its ambient stabilizer is injective. It then induces an endomorphism of the negative universal family in \cref{prop:min9}. By the uniqueness part of \cref{thm:negative-universal}, this endomorphism is the identity. Thus the effective $\PSp(E)$-stabilizer of $W$ is trivial, and no residual finite quotient identifies the choices in $\P(H/W)$. The smooth canonical sections form a dense open subset of this projective space. This proves the assertions.
\end{proof}

\section{Genus Ten}
\label{sec:ten}

Recall the hyperplane-section map
\[
\eta_{10}:\P(\E_{10})\dashrightarrow\SA_8,
\qquad (C,H)\longmapsto[C\cap H].
\]
where $\E_{10}$ is the Hodge bundle. We begin with the existence result of Stevens \cite[Theorem~4.7 and its proof]{Stevens2026}.

\begin{Thm}[Stevens]\label[Thm]{thm:stevens10}
A general self-associated configuration of eighteen points in $\P^8$ is a hyperplane section of a smooth canonical curve of genus $10$. Equivalently, $\eta_{10}$ is dominant.
\end{Thm}

We prove uniqueness through the negative deformation theory of the affine cone. For a configuration $\Gamma\subset\P(U)=\P^8$, write $C_\Gamma=\widehat\Gamma\subset U$.

\begin{Thm}\label{thm:tangent10}
For a general $[\Gamma]\in\SA_8$, one has
\[
\dim T^1_{C_\Gamma}(-1)=1,\qquad
T^1_{C_\Gamma}(j)=0\quad(j\leq-2).
\]
\end{Thm}

\begin{proof}
By the dominance in \cref{thm:stevens10}, it suffices to compute for $\Gamma=D\cap H$, where $(D,H)$ is a general pair in $\P(\E_{10})$. Let $R$ be the homogeneous coordinate ring of $D\subset\P^9$.

By \cite[Theorem~6.4]{Wahl1997}, one has $T^2_R=0$. Corollary~1.6 and Proposition~1.8 of the same paper \cite{Wahl1997} give
\[
T^2_R(-1)\simeq(\ker\Phi_D)^\vee,
\qquad
T^1_R(-1)\simeq(\coker\Phi_D)^\vee,
\]
where $\Phi_D$ is the Gauss--Wahl map. Thus $\Phi_D$ is injective. Its source and target both have dimension $45$, so it is an isomorphism and $T^1_R(-1)=0$.

For $j\leq-2$, \cref{rem:ribbon-normal-bundle} identifies $T^1_R(j)$ with $\H^0(D,N_{D/\P^9}(j))$. The general genus $10$ curve has Clifford index four, so these groups vanish by \cite[Lemma~3.6 and the following discussion]{CilibertoDedieuSernesi2020}.

Let $\ell\in R_1$ define $H$. The canonical coordinate ring is Cohen--Macaulay, so \cref{lem:linear-section-coordinate-ring} identifies the coordinate ring of $\Gamma$ with $B=R/(\ell)$ and shows that $\ell$ is regular. Hence \cref{lem:hyperplane-tangent-bound} gives
\[
\dim T^1_B(-1)\leq1,\qquad T^1_B(j)=0\quad(j\leq-2).
\]

By \cref{lem:graded-flatness}, the projection $\widehat D\to\A^1$ is a flat negative deformation with central fiber $C_\Gamma$. Each nonzero fiber is isomorphic to $D\setminus\Gamma$ and is therefore smooth. If its Kodaira--Spencer class were zero, \cref{rem:lower-negative-role} would force the classifying map to be constant. The family would then be trivial, and every fiber would be isomorphic to the singular cone $C_\Gamma$. This is impossible. Thus $T^1_B(-1)\neq0$, which proves the assertion.
\end{proof}

Let now $[\Gamma]\in\SA_8$ be general, and let $C\subset\P(V)=\P^9$ be any smooth canonical curve with $U\subset V$ a hyperplane and $C\cap\P(U)=\Gamma$. Choose a linear form $t\in V^\vee$ with kernel $U$. Its restriction to the affine cone defines a $\Gm$-equivariant projection
\[
\pi_C:\widehat{C}\longrightarrow\A^1.
\]

\begin{Prop}\label{prop:min10}
The projection $\pi_C$ is a marked algebraic negative universal deformation of $C_\Gamma$. Its base coordinate has weight one.
\end{Prop}

\begin{proof}
The canonical coordinate ring is Cohen--Macaulay, so \cref{lem:linear-section-coordinate-ring,lem:graded-flatness} give flatness and identify the central fiber with $C_\Gamma$. Each nonzero fiber is isomorphic to $C\setminus\Gamma$ and is smooth. The same argument as in the proof of \cref{thm:tangent10} therefore shows that the Kodaira--Spencer class is nonzero. By \cref{thm:tangent10}, the negative tangent space is one-dimensional and concentrated in degree $-1$. Thus the Kodaira--Spencer map is an isomorphism, and \cref{lem:linear-base-criterion} applies.
\end{proof}

\begin{Thm}\label{thm:pet10}
The map $\eta_{10}$ is birational. Equivalently, a general self-associated configuration of eighteen points in $\P^8$ has, up to projective equivalence, a unique extension to a smooth canonical curve of genus $10$ in $\P^9$.
\end{Thm}

\begin{proof}
Both spaces are irreducible, and
\[
\dim\P(\E_{10})=(3\cdot10-3)+9=36,
\qquad
\dim\SA_8=\frac{8\cdot9}{2}=36.
\]
By \cref{thm:stevens10}, the map $\eta_{10}$ is dominant and therefore generically finite. We prove that its general fiber consists of one point.

Let $(C,H)$ and $(C',H')$ have projectively equivalent hyperplane sections that represent the same general point of $\SA_8$. Choose a linear lift of this equivalence and use it to mark both central cones by the same $C_\Gamma$. By \cref{prop:min10}, the associated projections are marked negative universal deformations of $C_\Gamma$. Therefore \cref{lem:unique-extension} extends the prescribed equivalence of the sections to a projective equivalence of pairs
\[
(C,H)\simeq(C',H').
\]
Thus $\eta_{10}$ is generically injective and therefore it is birational.
\end{proof}

\begin{Cor}\label{cor:stable-birational10}
There is a birational equivalence
\[
\SA_8\dashrightarrow\cM_{10}\times\P^9.
\]
In particular, $\SA_8$ and $\cM_{10}$ are stably birational.
\end{Cor}

\begin{proof}
By \cref{thm:pet10}, the space $\SA_8$ is birational to $\P(\E_{10})$. The rank ten vector bundle $\E_{10}$ is trivial over a dense open subset of $\cM_{10}^\circ$. Its projectivization is therefore birational to $\cM_{10}\times\P^9$.
\end{proof}

\section{Genus Eleven}
\label{sec:eleven}

In genus $11$, Mukai \cite{Mukai1996} reconstructs the K3 surface from the curve through moduli spaces of stable bundles. More precisely, for a general curve $C$ of genus $11$, the Brill--Noether locus
\[
T_C:=\bigl\{[E]: E \text{ is a stable rank two bundle on } C,\ \det E\simeq K_C,\ \H^0(C,E)\geq7\bigr\}
\]
is a K3 surface with a natural polarization $h_C$ of genus $11$. The surface that contains $C$ is then the moduli space of $h_C$-stable rank two sheaves $F$ on $T_C$ with $\det F\simeq h_C$ and $\chi(F)=7$. The universal bundle induces the embedding of $C$ into this second surface \cite[Theorems~1--2 and Corollary~1]{Mukai1996}.

Let $C\subset\P(U)=\P^{10}$ be a general canonically embedded curve of genus $11$ and let $\P(W)\subset\P(U)$ be a general hyperplane. Then $\dim U=11$, $\dim W=10$, and
\[
\Gamma=C\cap\P(W)
\]
is a reduced self-associated configuration of twenty points in $\P^9$. Write $B=\C[\widehat\Gamma]$ for its homogeneous coordinate ring.

By Mukai's construction recalled above, $C$ is a hyperplane section of a smooth primitively polarized K3 surface $(S,L)$ of genus $11$, embedded by $|L|$ in $\P(V)=\P^{11}$. Thus we may choose a flag $W\subset U\subset V$, with $\dim V=12$, such that
\[
C=S\cap\P(U),\qquad \Gamma=S\cap\P(W).
\]
We use the existence of this surface. Its reconstruction from $\Gamma$, rather than from $C$, will follow from the deformation argument below.

We first obtain an upper bound from the intermediate canonical curve. Let $R=\C[\widehat{C}]$. Since $C$ is arithmetically Cohen--Macaulay, \cref{lem:linear-section-coordinate-ring} gives $B=R/(\ell)$, where $\ell\in R_1$ is the non-zero-divisor that defines $\Gamma$ on $C$. As before, write $T^i_R=T^i(R/\C;R)$.

\begin{Prop}\label[Prop]{prop:tangent11-upper}
For a general canonical hyperplane section $\Gamma$ as above,
\[
\dim T^1_{\widehat\Gamma}(-1)\leq2,
\qquad
T^1_{\widehat\Gamma}(j)=0\quad(j\leq-2).
\]
\end{Prop}

\begin{proof}
A general genus $11$ curve is a general hyperplane section of a general prime genus $11$ K3 surface. The Corank One Theorem for the Gauss--Wahl map \cite[Theorem~4]{CilibertoLopezMiranda1993}, together with \cite[Corollary~1.6]{Wahl1997}, gives
\[
\dim T^1_R(-1)=1.
\]
For $j\leq-2$, the normal-bundle description used in the proof of \cref{thm:tangent10} gives
\[
T^1_R(j)\simeq \H^0\bigl(C,N_{C/\P^{10}}(j)\bigr)=0.
\]
The vanishing follows from \cite[Lemma~3.6 and the following discussion]{CilibertoDedieuSernesi2020}, since a general genus $11$ curve has Clifford index five. Moreover, \cite[Corollaries~1.6 and~5.7]{Wahl1997} gives
\[
T^2_R(j)\simeq H^1\bigl(\P^{10},\mathcal I_C^2(1-j)\bigr)^\vee=0
\qquad(j\leq-2).
\]
The asserted bound and vanishing now follow from \cref{lem:hyperplane-tangent-bound}.
\end{proof}

The inclusion $W\subset V$ defines the quotient projection
\[
\pi_W:\widehat S\longrightarrow V/W\simeq\A^2.
\]
The next proposition applies to every smooth K3 surface with $\Gamma$ as a codimension-two linear section.

\begin{Prop}\label[Prop]{prop:min11}
Let $\Gamma\subset\P(W)$ be a general canonical hyperplane section as above. Suppose that $S\subset\P(V)=\P^{11}$ is a smooth polarized K3 surface of genus $11$, embedded by its complete polarization, and that $S\cap\P(W)=\Gamma$ scheme-theoretically. Then the projection $\pi_W:\widehat S\to V/W$ is a marked algebraic negative universal deformation of $\widehat\Gamma$. Its Kodaira--Spencer map is an isomorphism
\[
V/W\xrightarrow{\sim}T^1_{\widehat\Gamma}(-1),
\]
and
\[
\dim T^1_{\widehat\Gamma}(-1)=2,
\qquad
T^1_{\widehat\Gamma}(j)=0\quad(j\leq-2).
\]
\end{Prop}

\begin{proof}
We prove that the Kodaira--Spencer map is injective. The coordinate ring of $S$ is Cohen--Macaulay, and $\Gamma$ is a linear section of the expected codimension. Thus \cref{lem:linear-section-coordinate-ring,lem:graded-flatness} give a flat projection $\pi_W$ with central fiber $\widehat\Gamma$.

Suppose that a nonzero vector in $V/W$ lies in the kernel of the Kodaira--Spencer map, and let $\Lambda\subset V/W$ be the line it spans. By \cref{prop:tangent11-upper,rem:lower-negative-role}, the restricted deformation over $\Lambda$ is graded trivial.

Let $U_\Lambda\subset V$ be the inverse image of $\Lambda$. The total space of the restricted deformation is the affine cone over
\[
C_\Lambda:=S\cap\P(U_\Lambda).
\]
Graded triviality identifies its coordinate ring with $B[t]$, where $\deg t=1$. Consequently, $C_\Lambda$ is projectively equivalent to the projective cone over $\Gamma$.

Since $\Gamma$ spans $\P(W)\simeq\P^9$, the tangent space at the vertex of this projective cone has dimension ten. However, $C_\Lambda$ is a closed subscheme of the smooth surface $S$, so its tangent space at every point has dimension at most two. This contradiction proves injectivity.

The upper bound in \cref{prop:tangent11-upper} shows that the Kodaira--Spencer map is an isomorphism. The assertion follows from \cref{lem:linear-base-criterion}.
\end{proof}

Let $\E_{11}$ be the Hodge bundle and define
\[
Z_{11}:=\overline{\operatorname{Im}\bigl(\eta_{11}:\P(\E_{11})\dashrightarrow\SA_9\bigr)}.
\]

\begin{Thm}\label[Thm]{thm:pet11}
A general $\Gamma\in Z_{11}$ determines, up to projective equivalence, a unique smooth polarized K3 surface $S\subset\P^{11}$ of genus $11$, embedded by its complete polarization, for which $\Gamma$ is a codimension-two linear section. Every smooth canonical genus $11$ extension of $\Gamma$ is projectively equivalent to a smooth member of the pencil of hyperplane sections of $S$ through $\Gamma$.

The fiber over a general point of
\[
\eta_{11}:\P(\E_{11})\dashrightarrow Z_{11}
\]
is birational to $\P^1$. Consequently, $Z_{11}$ has dimension $39$ and codimension $6$ in $\SA_9$.
\end{Thm}

\begin{proof}
Fix a general $\Gamma$ obtained from a flag $W\subset U\subset V$ as above, with
\[
C=S\cap\P(U),\qquad \Gamma=S\cap\P(W).
\]
The existence of $S$ follows from Mukai's construction.

\textit{Step 1. Uniqueness of the K3 surface.} Let $S'\subset\P(V')$ be another smooth polarized K3 surface of genus $11$, embedded by its complete polarization, with a codimension-two section projectively equivalent to $\Gamma$. Choose a linear lift of this equivalence to identify the central cones.

By \cref{prop:min11}, the projections associated with $S$ and $S'$ are marked negative universal deformations. Hence \cref{thm:negative-universal} gives an equivariant isomorphism of their bases and a graded isomorphism
\[
\psi:\C[\widehat S']\xrightarrow{\sim}\C[\widehat S]
\]
that identifies the ideals of the central fibers and induces the prescribed identification on their coordinate rings. Its degree-one part is a linear isomorphism $(V')^\vee\to V^\vee$. As in the proof of \cref{lem:unique-extension}, the dual induces a projectivity $\P(V)\to\P(V')$ that maps $S$ onto $S'$ and extends the prescribed equivalence of the sections. This proves uniqueness.

\textit{Step 2. Smooth canonical extensions.} Let $C'\subset\P(U')=\P^{10}$ be another smooth canonical extension of $\Gamma$, with $\Gamma\subset\P(W)\subset\P(U')$. Since $C'$ is arithmetically Cohen--Macaulay, \cref{lem:linear-section-coordinate-ring,lem:graded-flatness} give a marked negative deformation
\[
\widehat{C}'\longrightarrow U'/W\simeq\A^1.
\]
By \cref{prop:min11}, this deformation is induced from $\widehat S\to V/W$ by a unique $\Gm$-equivariant classifying map
\[
f:U'/W\longrightarrow V/W.
\]
All coordinates have weight one, so $f$ is linear. Moreover, $f\neq0$. Otherwise the deformation would be trivial and every fiber would be isomorphic to the singular cone $\widehat\Gamma$, whereas its nonzero fibers are isomorphic to the smooth affine curve $C'\setminus\Gamma$.

Thus $\Lambda:=\operatorname{Im}f$ is a line in $V/W$, and $f$ identifies $U'/W$ with $\Lambda$. Let $U_\Lambda\subset V$ be its inverse image. The pullback of $\widehat S\to V/W$ to $\Lambda$ is
\[
\widehat{C_\Lambda}\longrightarrow\Lambda,
\qquad
C_\Lambda:=S\cap\P(U_\Lambda).
\]
Universality gives a graded isomorphism between this family and $\widehat{C}'\to U'/W$, after the base identification supplied by $f$. The degree-one argument in the proof of \cref{lem:unique-extension} therefore gives a projective equivalence between $C'$ and $C_\Lambda$ that respects the identification of $\Gamma$.

Conversely, every smooth member $C_\Lambda$ of this pencil is a canonical curve of genus $11$ by adjunction, and its intersection with $\P(W)$ is $\Gamma$. The pencil contains the original smooth curve $C$, so its smooth members form a nonempty open subset of
\[
\P(V/W)\simeq\P^1.
\]

\textit{Step 3. General fiber.} Let $\Omega\subset\P(V/W)$ be the open subset for which $C_\Lambda$ is smooth and has trivial automorphism group. This subset is nonempty because it contains the point corresponding to the original general curve $C$.

We first retain the identification of each central section with the fixed configuration $\Gamma$. Step~2 shows that every such marked extension is represented by a point of $\Omega$. Distinct points give inequivalent marked extensions. Indeed, a projective equivalence compatible with the markings admits, after a scalar adjustment, a linear lift that identifies the marked cone deformations. The uniqueness of the classifying maps then forces their image lines in $V/W$ to coincide. Thus $\Omega$ parametrizes the marked extensions, up to projective equivalence.

Let $G$ be the projective automorphism group of $\Gamma$. This group is finite. The action of $G$ in $\Gamma$ is faithful since $\Gamma$ contains a projective frame. We will construct an action on
\[
\P\bigl(T^1_{\widehat\Gamma}(-1)\bigr)\simeq\P(V/W).
\]
Choose a linear lift of a projectivity of $\Gamma$ and use its action on the deformation space of the cone. Different lifts differ by a scalar and therefore induce the same action on this projective space.

Two marked extensions determine the same point of the fiber of $\eta_{11}$ precisely when their markings differ by an element of $G$. The pencil therefore induces a birational identification of that fiber with $\Omega/G$. Since a finite quotient of $\P^1$ over $\C$ is a rational curve, the fiber over a general $[\Gamma]\in Z_{11}$ is birational to $\P^1$.

\textit{Step 4. Dimension and codimension of the image.} The Hodge bundle $\E_{11}$ has rank eleven over $\cM_{11}^\circ$, therefore
\[
\dim\P(\E_{11})=(3\cdot11-3)+(11-1)=40.
\]
By Step~3, the general fiber of $\eta_{11}$ has dimension one. Hence
\[
\dim Z_{11}=40-1=39.
\]
Finally, $\dim\SA_9=9\cdot10/2=45$, so $Z_{11}$ has codimension six in $\SA_9$.
\end{proof}

\section{Reconstruction in genus at least twelve}
\label{sec:higher-genus}

For $g\geq 12$, let $Z_g\subset\SA_{g-2}$ be the closure of the image of the canonical hyperplane-section map
\[
\eta_g\colon \P(\E_g)\dashrightarrow\SA_{g-2},
\qquad (C,H)\longmapsto[C\cap H].
\]

\begin{Thm}\label[Thm]{thm:higher-genus-reconstruction}
For every $g\geq 12$, the map $\eta_g$ is birational onto $Z_g$. In particular, a general point of $Z_g$ has a unique smooth canonical extension up to projective equivalence, and
\[
\operatorname{codim}_{\SA_{g-2}} Z_g
=\frac{(g-1)(g-10)}{2}.
\]
\end{Thm}

\begin{proof}
Let $C\subset\P^{g-1}$ be a general canonical curve of genus $g$, and let $\Gamma=C\cap H$ be a general hyperplane section. Let $R=\C[\widehat{C}]$ and $B=\C[\widehat\Gamma]$. Since $C$ is arithmetically Cohen--Macaulay, \cref{lem:linear-section-coordinate-ring} gives $B=R/(\ell)$, where $\ell\in R_1$ is the non-zero-divisor defining $H$.

By \cite[Theorem~8.7]{CilibertoHarrisMiranda1988}, the Wahl map $\Phi_C$ is surjective. Thus $T^1_R(-1)=0$ by \cite[Corollary~1.6]{Wahl1997}. Since $\operatorname{Cliff}(C)>2$, the twisted normal bundle vanishing in \cite[Lemma~3.6 and the discussion following it]{CilibertoDedieuSernesi2020} gives $T^1_R(j)=0$ for $j\leq-2$. Moreover, \cite[Corollaries~1.6 and~5.7]{Wahl1997} gives $T^2_R(j)=0$ for $j\leq-2$. Hence \cref{lem:hyperplane-tangent-bound} yields
\[
\dim T^1_B(-1)\leq 1,
\qquad
T^1_B(j)=0\quad\text{for }j\leq-2.
\]

The projection $\widehat{C}\to\A^1$ defined by $\ell$ is a flat graded deformation of $\widehat\Gamma$ by \cref{lem:graded-flatness}. Each nonzero fiber is isomorphic to $C\setminus\Gamma$ and is therefore smooth. By \cref{rem:lower-negative-role}, a zero Kodaira--Spencer class would make the deformation trivial, which is impossible since $\widehat\Gamma$ is singular. Consequently $\dim T^1_B(-1)=1$, and \cref{lem:linear-base-criterion} identifies the projection with the negative universal deformation of $\widehat\Gamma$.

Now let $(C',H')$ be any other smooth canonical extension of $\Gamma$, and choose a projective identification $C'\cap H'\simeq\Gamma$. The corresponding projection $\widehat{C}'\to\A^1$ again has smooth nonzero fibers. Its Kodaira--Spencer class is therefore nonzero by the same argument, so this projection also realizes the negative universal deformation of the marked cone. By \cref{lem:unique-extension}, the chosen identification extends to a projective equivalence $(C',H')\simeq(C,H)$.

Thus $\eta_g$ is generically injective and hence birational onto $Z_g$. The codimension follows from $\dim Z_g=4g-4$ and $\dim\SA_{g-2}=(g-1)(g-2)/2$.
\end{proof}

\begin{Rem}\label[Rem]{rem:betti-reconstruction}
Let $C$ be any smooth non-hyperelliptic canonical curve and let $\Gamma=C\cap H$. For a general point of $Z_g$ with $g\geq12$, \cref{thm:higher-genus-reconstruction} also recovers the canonical ring and hence the differentials of its minimal resolution up to graded isomorphism. This mimicks a part of Mukai's programme and its solution by Arbarello-Bruno-Sernesi \cite{ArbarelloBrunoSernesi2014} and Feyzbakhsh \cite{Feyzbakhsh2020}.
\end{Rem}
We finish by stating one more time our extension setup. Recall that the forgetful map $m_g:\mathcal P_g\dashrightarrow\cM_g$ sends a pair $((S,L),C)$, with $(S,L)$ a primitively polarized K3 surface and $C\in|L|$ smooth, to $[C]$. The map $m_{10}$ has divisorial image, $m_{11}$ is birational onto $\cM_{11}$, and $m_{12}$ has a gnerically one-dimensonal fibers over its image. For every $g\geq13$, the map $m_g$ is birational onto its image \cite[Theorem~5]{CilibertoLopezMiranda1993}\cite[\S2.5]{CilibertoDedieuSernesi2020}. The same sequence occurs one genus lower for the canonical hyperplane-section maps. The image of $\eta_9$ has closure the divisor $D_9\subset\SA_7$, the map $\eta_{10}$ is birational onto $\SA_8$, and the general fiber of $\eta_{11}$ over $Z_{11}$ is a pencil. For every $g\geq12$, the map $\eta_g$ is birational onto its image closure $Z_g$. We wonder whether a full reconstruction as a moduli space might be done.

\bibliography{references}

@article{BettiKayser2025,
  author        = {Betti, Barbara and Kayser, Leonie},
  title         = {Mukai lifting of self-dual points in $\mathbb{P}^6$},
  journal       = {Experimental Mathematics},
  year          = {2025},
  doi           = {10.1080/10586458.2025.2513603},
  eprint        = {2406.02734},
  eprinttype    = {arxiv},
  eprintclass   = {math.AG}
}

@article{ChristophersenIlten2017,
  author        = {Christophersen, Jan A. and Ilten, Nathan O.},
  title         = {Vanishing cotangent cohomology for {P}l{\"u}cker algebras},
  journal       = {Communications in Algebra},
  volume        = {45},
  number        = {9},
  pages         = {3929--3947},
  year          = {2017},
  eprint        = {1409.3432},
  eprinttype    = {arxiv},
  url           = {https://arxiv.org/abs/1409.3432}
}

@article{CilibertoDedieuSernesi2020,
  author        = {Ciliberto, Ciro and Dedieu, Thomas and Sernesi, Edoardo},
  title         = {Wahl maps and extensions of canonical curves and {K3} surfaces},
  journal       = {Journal f{\"u}r die reine und angewandte Mathematik},
  volume        = {761},
  pages         = {219--245},
  year          = {2020},
  doi           = {10.1515/crelle-2018-0016},
  eprint        = {1802.04618},
  eprinttype    = {arxiv}
}

@article{GeigerHashimotoSturmfelsVlad2024,
  author        = {Geiger, Alheydis and Hashimoto, Sachi and Sturmfels, Bernd and Vlad, Raluca},
  title         = {Self-dual matroids from canonical curves},
  journal       = {Experimental Mathematics},
  volume        = {33},
  number        = {4},
  pages         = {701--722},
  year          = {2024},
  doi           = {10.1080/10586458.2023.2239282},
  eprint        = {2212.05910},
  eprinttype    = {arxiv},
  eprintclass   = {math.AG}
}

@incollection{Mukai1993,
  author    = {Mukai, Shigeru},
  title     = {Curves and {G}rassmannians},
  booktitle = {Algebraic Geometry and Related Topics},
  series    = {Conference Proceedings and Lecture Notes in Algebraic Geometry},
  volume    = {1},
  publisher = {International Press},
  address   = {Cambridge, MA},
  year      = {1993},
  pages     = {19--40}
}

@article{EP00,
  author  = {Eisenbud, David and Popescu, Sorin},
  title   = {The projective geometry of the {G}ale transform},
  journal = {Journal of Algebra},
  volume  = {230},
  number  = {1},
  year    = {2000},
  pages   = {127--173}
}

@article{Petrakiev2009,
  author        = {Petrakiev, Ivan},
  title         = {On self-associated sets of points in small projective spaces},
  journal       = {Communications in Algebra},
  volume        = {37},
  number        = {2},
  pages         = {397--405},
  year          = {2009},
  doi           = {10.1080/00927870802451407},
  eprint        = {math/0604518},
  eprinttype    = {arxiv}
}

@article{Pinkham1974,
  author  = {Pinkham, Henry},
  title   = {Deformations of algebraic varieties with {$G_m$}-action},
  journal = {Ast{\'e}risque},
  volume  = {20},
  year    = {1974},
  url     = {https://numdam.org/item/AST_1974__20__1_0/}
}

@article{Stevens2026,
  author        = {Stevens, Jan},
  title         = {Non-smoothable curve singularities},
  journal       = {Journal of Singularities},
  volume        = {29},
  pages         = {100--122},
  year          = {2026},
  eprint        = {2504.00854},
  eprinttype    = {arxiv},
  doi           = {10.5427/jsing.2026.29d},
  url           = {https://research.chalmers.se/publication/552651/file/552651_Fulltext.pdf}
}

@article{SlupinskiStanton2015,
  author  = {Slupinski, Marcus J. and Stanton, Robert J.},
  title   = {The Geometry of Special Symplectic Representations},
  journal = {Journal of Algebra},
  volume  = {428},
  year    = {2015},
  pages   = {149--189},
  doi     = {10.1016/j.jalgebra.2015.01.008}
}

@book{Sernesi2006,
  author    = {Sernesi, Edoardo},
  title     = {Deformations of Algebraic Schemes},
  series    = {Grundlehren der mathematischen Wissenschaften},
  volume    = {334},
  publisher = {Springer},
  address   = {Berlin},
  year      = {2006}
}

@book{Stevens2003,
  author    = {Stevens, Jan},
  title     = {Deformations of Singularities},
  series    = {Lecture Notes in Mathematics},
  volume    = {1811},
  publisher = {Springer},
  year      = {2003},
  address   = {Berlin, Heidelberg},
  isbn      = {978-3-540-00560-5},
  doi       = {10.1007/b10642}
}

@article{Cas89,
  author  = {Castelnuovo, Guido},
  title   = {Su certi gruppi associati di punti},
  journal = {Rendiconti del Circolo Matematico di Palermo},
  volume  = {3},
  year    = {1889},
  pages   = {179--192}
}

@article{Co15,
  author  = {Coble, Arthur B.},
  title   = {Point sets and allied {C}remona groups {I}},
  journal = {Transactions of the American Mathematical Society},
  volume  = {16},
  year    = {1915},
  pages   = {155--198}
}

@article{Co16,
  author  = {Coble, Arthur B.},
  title   = {Point sets and allied {C}remona groups {II}},
  journal = {Transactions of the American Mathematical Society},
  volume  = {17},
  year    = {1916},
  pages   = {345--388}
}

@article{Co17,
  author  = {Coble, Arthur B.},
  title   = {Point sets and allied {C}remona groups {III}},
  journal = {Transactions of the American Mathematical Society},
  volume  = {18},
  year    = {1917},
  pages   = {331--372}
}

@article{Co22,
  author  = {Coble, Arthur B.},
  title   = {Associated sets of points},
  journal = {Transactions of the American Mathematical Society},
  volume  = {24},
  year    = {1922},
  pages   = {1--20}
}

@article{Mu18,
  author  = {Musselman, John Rogers},
  title   = {The Set of Eight Self-Associated Points in Space},
  journal = {American Journal of Mathematics},
  volume  = {40},
  number  = {1},
  year    = {1918},
  pages   = {69--86}
}

@article{Ba38,
  author  = {Bath, F.},
  title   = {Ten associated points and quartic and quintic curves in
             $[4]$},
  journal = {Journal of the London Mathematical Society},
  volume  = {13},
  year    = {1938},
  pages   = {198--201}
}

@article{Bab48,
  author  = {Babbage, D. W.},
  title   = {Twelve associated points in $[5]$},
  journal = {Journal of the London Mathematical Society},
  volume  = {23},
  year    = {1948},
  pages   = {58--64}
}

@book{DO88,
  author    = {Dolgachev, Igor and Ortland, David},
  title     = {Point Sets in Projective Spaces and Theta Functions},
  series    = {Ast\'erisque},
  volume    = {165},
  publisher = {Soci\'et\'e Math\'ematique de France},
  year      = {1988}
}

@incollection{Lopez2023,
  author    = {Lopez, Angelo Felice},
  title     = {On the {E}xtendability of {P}rojective {V}arieties: {A} {S}urvey},
  booktitle = {The Art of Doing Algebraic Geometry},
  editor    = {Dedieu, Thomas and Flamini, Flaminio and Fontanari, Claudio
               and Galati, Concettina and Pardini, Rita},
  series    = {Trends in Mathematics},
  publisher = {Birkh\"auser/Springer},
  address   = {Cham},
  year      = {2023},
  pages     = {261--291},
  doi       = {10.1007/978-3-031-11938-5_11},
  isbn      = {978-3-031-11937-8},
  note      = {With an appendix by Thomas Dedieu, ``Extendability of
               canonical models of plane quintics''}
}

@article{Chow1949,
  author  = {Chow, Wei-Liang},
  title   = {On the geometry of algebraic homogeneous spaces},
  journal = {Ann. of Math. (2)},
  volume  = {50},
  year    = {1949},
  pages   = {32--67}
}

@article{Demazure1977,
  author  = {Demazure, Michel},
  title   = {Automorphismes et d{\'e}formations des vari{\'e}t{\'e}s de {Borel}},
  journal = {Invent. Math.},
  volume  = {39},
  number  = {2},
  year    = {1977},
  pages   = {179--186},
  doi     = {10.1007/BF01390108}
}

@article{Mukai2010,
  author  = {Mukai, Shigeru},
  title   = {Curves and symmetric spaces, {II}},
  journal = {Annals of Mathematics},
  series  = {2},
  volume  = {172},
  number  = {3},
  year    = {2010},
  pages   = {1539--1558},
  doi     = {10.4007/annals.2010.172.1539}
}

@article{Pinkham1978,
  author  = {Pinkham, Henry},
  title   = {Deformations of normal surface singularities with {$C^*$} action},
  journal = {Mathematische Annalen},
  volume  = {232},
  number  = {1},
  pages   = {65--84},
  year    = {1978},
  doi     = {10.1007/BF01420623}
}

@article{Looijenga1984,
  author  = {Looijenga, Eduard},
  title   = {The smoothing components of a triangle singularity. {II}},
  journal = {Mathematische Annalen},
  volume  = {269},
  number  = {3},
  pages   = {357--387},
  year    = {1984},
  doi     = {10.1007/BF01450700}
}

@article{Wahl1997,
  author  = {Wahl, Jonathan},
  title   = {On cohomology of the square of an ideal sheaf},
  journal = {Journal of Algebraic Geometry},
  volume  = {6},
  number  = {3},
  pages   = {481--511},
  year    = {1997},
  eprint  = {alg-geom/9601027},
  archivePrefix = {arXiv}
}

@article{CilibertoLopezMiranda1998,
  author  = {Ciliberto, Ciro and Lopez, Angelo Felice and Miranda, Rick},
  title   = {Classification of varieties with canonical curve section via
             {Gaussian} maps on canonical curves},
  journal = {American Journal of Mathematics},
  volume  = {120},
  number  = {1},
  pages   = {1--21},
  year    = {1998},
  doi     = {10.1353/ajm.1998.0001}
}

@article{CilibertoLopezMiranda1993,
  author = {Ciliberto, Ciro and Lopez, Angelo Felice and Miranda, Rick},
  title = {Projective degenerations of {K3} surfaces, {G}aussian maps, and {F}ano threefolds},
  journal = {Inventiones Mathematicae},
  volume = {114}, pages = {641--667}, year = {1993},
  doi = {10.1007/BF01232682}
}

@article{CilibertoLopezMiranda2021,
  author = {Ciliberto, Ciro and Lopez, Angelo Felice and Miranda, Rick},
  title = {Corrigendum to ``Classification of varieties with canonical curve section via {G}aussian maps on canonical curves''},
  journal = {American Journal of Mathematics},
  volume = {143}, number = {6}, pages = {1661--1663}, year = {2021}
}

@article{Swinarski2025,
  author  = {Swinarski, David},
  title   = {Some Singular Curves in {Mukai}'s Model of {$\overline{M}_7$}},
  journal = {Experimental Mathematics},
  year    = {2025},
  doi     = {10.1080/10586458.2025.2471937},
  eprint  = {2304.12936},
  eprinttype = {arxiv}
}

@article{SchichoSchreyerWeimann2013,
  author  = {Schicho, Josef and Schreyer, Frank-Olaf and Weimann, Martin},
  title   = {Computational aspects of gonal maps and radical parametrization of curves},
  journal = {Applicable Algebra in Engineering, Communication and Computing},
  volume  = {24},
  number  = {5},
  pages   = {313--341},
  year    = {2013},
  doi     = {10.1007/s00200-013-0205-0},
  eprint  = {1304.2551},
  eprinttype = {arxiv}
}

@misc{StacksProject,
  author       = {{The Stacks Project Authors}},
  title        = {The Stacks Project},
  year         = {2026},
  howpublished = {\url{https://stacks.math.columbia.edu}}
}

@article{Wahl1987,
  author  = {Wahl, Jonathan},
  title   = {The {Jacobian} algebra of a graded {Gorenstein} singularity},
  journal = {Duke Mathematical Journal},
  volume  = {55},
  number  = {4},
  pages   = {843--871},
  year    = {1987},
  doi     = {10.1215/S0012-7094-87-05540-2}
}

@incollection{Mukai1996,
  author    = {Mukai, Shigeru},
  title     = {Curves and {K3} surfaces of genus eleven},
  booktitle = {Moduli of Vector Bundles},
  series    = {Lecture Notes in Pure and Applied Mathematics},
  volume    = {179},
  pages     = {189--197},
  publisher = {Marcel Dekker},
  address   = {New York},
  year      = {1996},
  url       = {https://www.kurims.kyoto-u.ac.jp/~mukai/paper/genus11.pdf}
}

@misc{Hochster2020,
  author       = {Hochster, Melvin},
  title        = {Math 615 Lecture Notes},
  year         = {2020},
  howpublished = {University of Michigan, Winter 2020},
  url          = {https://sites.lsa.umich.edu/hochster/wp-content/uploads/sites/1337/2026/04/615W20.pdf}
}

@article{Lvovsky1992I,
  author  = {L'vovsky, S.},
  title   = {Extensions of projective varieties and deformations. I},
  journal = {Michigan Math. J.},
  volume  = {39},
  number  = {1},
  year    = {1992},
  pages   = {41--51},
  doi     = {10.1307/mmj/1029004452}
}

@article{Lvovsky1992II,
  author  = {L'vovsky, S.},
  title   = {Extensions of projective varieties and deformations. II},
  journal = {Michigan Math. J.},
  volume  = {39},
  number  = {1},
  year    = {1992},
  pages   = {65--70},
  doi     = {10.1307/mmj/1029004454}
}

@article{LichtenbaumSchlessinger1967,
  author  = {Lichtenbaum, Stephen and Schlessinger, Michael},
  title   = {The cotangent complex of a morphism},
  journal = {Transactions of the American Mathematical Society},
  volume  = {128},
  number  = {1},
  year    = {1967},
  pages   = {41--70},
  doi     = {10.2307/1994516}
}

@article{AltmannStevens1999,
  author  = {Altmann, Klaus and Stevens, Jan},
  title   = {Cotangent cohomology of rational surface singularities},
  journal = {Inventiones Mathematicae},
  volume  = {138},
  number  = {1},
  year    = {1999},
  pages   = {163--181},
  doi     = {10.1007/s002229900005}
}

@article{CilibertoHarrisMiranda1988,
  author  = {Ciliberto, Ciro and Harris, Joe and Miranda, Rick},
  title   = {On the surjectivity of the {Wahl} map},
  journal = {Duke Mathematical Journal},
  volume  = {57},
  number  = {3},
  year    = {1988},
  pages   = {829--858}
}

@article{ArbarelloBrunoSernesi2014,
  author  = {Arbarello, Enrico and Bruno, Andrea and Sernesi, Edoardo},
  title   = {{Mukai}'s program for curves on a {K3} surface},
  journal = {Algebraic Geometry},
  year    = {2014},
  volume  = {1},
  number  = {5},
  pages   = {532--557},
  doi     = {10.14231/AG-2014-023}
}

@article{Feyzbakhsh2020,
  author  = {Feyzbakhsh, Soheyla},
  title   = {{Mukai}'s program (reconstructing a {K3} surface from a curve)
             via wall-crossing},
  journal = {J. Reine Angew. Math.},
  year    = {2020},
  volume  = {765},
  pages   = {101--137},
  doi     = {10.1515/crelle-2019-0025},
  note    = {Erratum: ibid. 768 (2020), 183}
}
\bibliographystyle{alpha}

\end{document}